\documentclass[suppldata]{interact}

\usepackage{upgreek}
\usepackage[nopatch=all]{microtype}

\usepackage{float}
\usepackage{empheq}
\usepackage{yhmath}
\usepackage{booktabs}
\usepackage{mathrsfs}
\usepackage[hidelinks, hypertexnames=false]{hyperref}
\usepackage[capitalise,noabbrev]{cleveref}
\usepackage{graphicx, xcolor}
\usepackage{endnotes}

\allowdisplaybreaks

\DeclareMathOperator{\sgn}{sgn}

\usepackage{epstopdf}
\usepackage[caption=false]{subfig}

\usepackage[numbers,sort&compress]{natbib}
\bibpunct[, ]{[}{]}{,}{n}{,}{,}

\theoremstyle{plain}
\newtheorem{theorem}{Theorem}[section]
\newtheorem{lemma}[theorem]{Lemma}

\newtheorem{proposition}[theorem]{Proposition}

\theoremstyle{definition}
\newtheorem{definition}{Definition}[section]
\newtheorem{example}{Example}[section]
\newtheorem{question}{Question}[section]
\newtheorem{construction}{Construction}[section]

\theoremstyle{remark}
\newtheorem{remark}{Remark}[section]
\newtheorem{remarks}{Remarks}[section]

\numberwithin{equation}{section}

\crefname{construction}{Construction}{Constructions}
\crefname{question}{Question}{Questions}

\begin{document}


\title{\LARGE Density of the chordal distance for generalized stereographic projections}

\author{
\name{Ritwick Maity \thanks{R.~Maity. Email: ritwickmaitym@gmail.com}}
\affil{Indian Institute of Technology Indore, Simrol, Indore, 453552, India}
}

\microtypesetup{activate=false} 
\maketitle
\microtypesetup{activate=true}  

\begin{abstract}
In this article, we introduce a generalized stereographic projection $\uppi$ of a subset $D \subset \mathbb{R}^{n+1}$ on a unit sphere (or on a plane), and study the density of the chordal distance $\rho(x)=\lim_{y \to x}|\uppi(y)-\uppi(x)|/|y-x|$. In $\mathbb{R}^2$, we analyze the existence of this density and address the converse problem of constructing $\uppi(x)$ from a prescribed density $\rho(x)$. In particular, for the density $\rho(x)=2$, this converse problem of global construction is approached via approximation by rational Chebyshev functions. In $\mathbb{R}^3$, we establish that the differentiable stereographic images of $X_3=0$ possessing a density are precisely its conformal stereographic images. Furthermore, in $\mathbb{R}^2$ and $\mathbb{R}^3$, certain projections are constructed that are differentiable almost everywhere, yet whose density exists at every point. We also illustrate several anomalous limiting phenomena of the densities for a convergent sequence of projections. Finally, in $\mathbb{R}^2$, we provide a geometric interpretation of the density in terms of the limiting radius of the circle passing through $x$, $y$ and the north pole, as $y \to x$.
\end{abstract}

\begin{amscode}
	Primary 51N15, 51M15, 51F30; Secondary 53A04, 53A05.
\end{amscode}


\section{Introduction}
Dating back to antiquity, the stereographic projection is generally attributed to Hipparchus and Ptolemy, although its origins may be even older. It has long been used in geographical and celestial cartography, and its historical development is well documented in \cite{papabook}. To describe our mathematical framework, we first fix the notation used throughout this manuscript. Let $n \geq 1$ and $X_1, \dots, X_n, X_{n+1}$ denote the coordinate axes of $\mathbb{R}^{n+1}$. A variable in $\mathbb{R}^{n+1}$ is denoted by $X = (X_1, \dots, X_n, X_{n+1})$, whereas a point is represented by $x = (x_1, \dots, x_n, x_{n+1})$. The symbol $|x-y|$ stands for the standard Euclidean distance between two points $x, y \in \mathbb{R}^{n+1}$. The symbol $N$ denotes the north pole for a stereographic projection $\uppi(x)$, and $g(x,y)$ represents the associated chordal distance. In $\mathbb{R}^{n+1}$, the standard unit sphere $|X|=1$ is denoted by $\mathbb{S}^n$, the plane $X_{n+1}=0$ is denoted by $\mathbb{P}^n$, and the extended plane is denoted by $\overline{\mathbb{P}^n}=\mathbb{P}^n \cup \{\infty\}$. The symbols $\mathbb{S}$ and $S$ are used interchangeably to denote an arbitrary sphere.

\begin{figure}[H]
	\centering
	\subfloat[Projection on a unit sphere.]{%
		\includegraphics[width=0.45\textwidth]{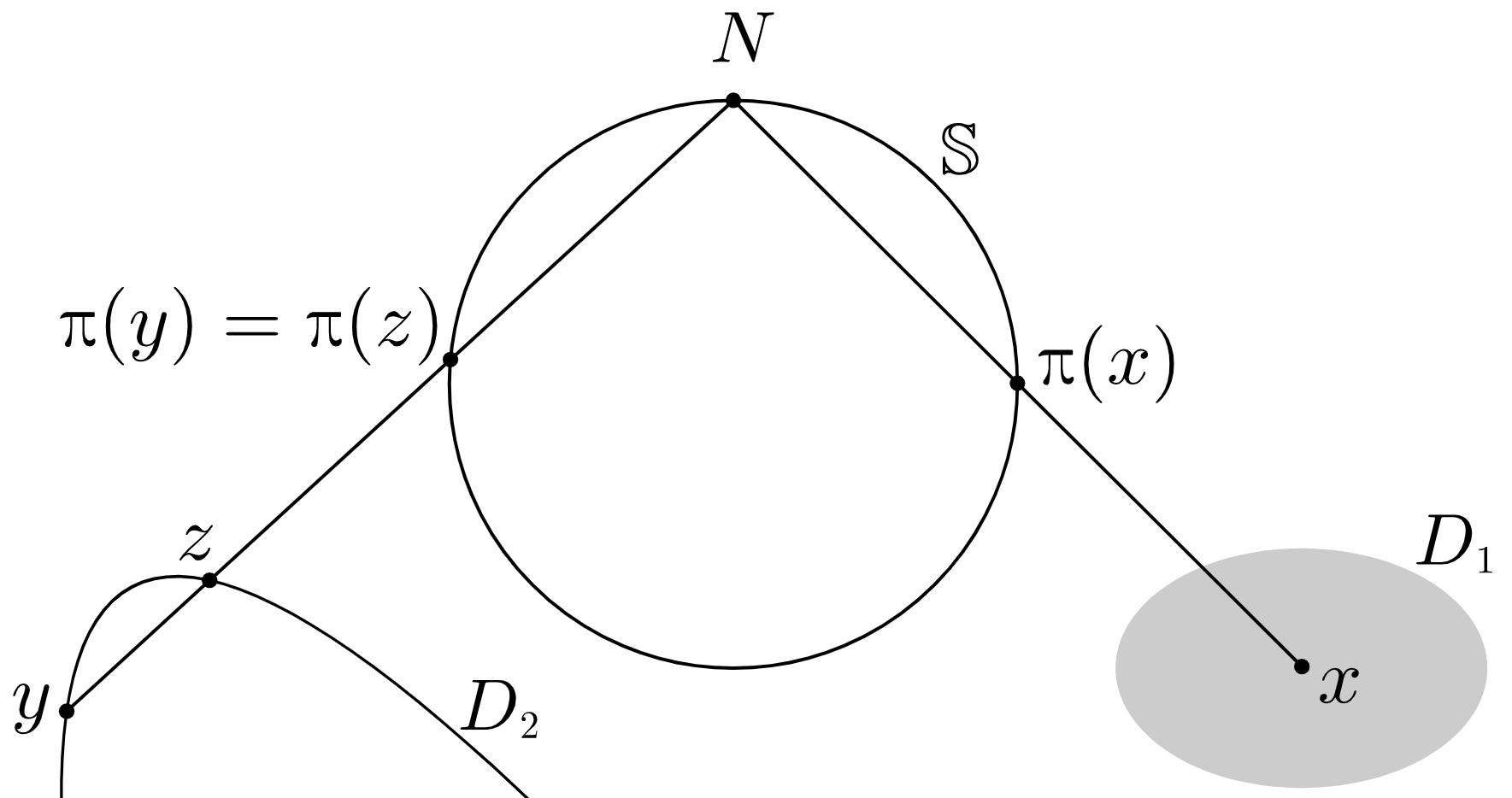}%
	}%
	\hfill
	\subfloat[Projection on a plane.]{%
		\includegraphics[width=0.45\textwidth]{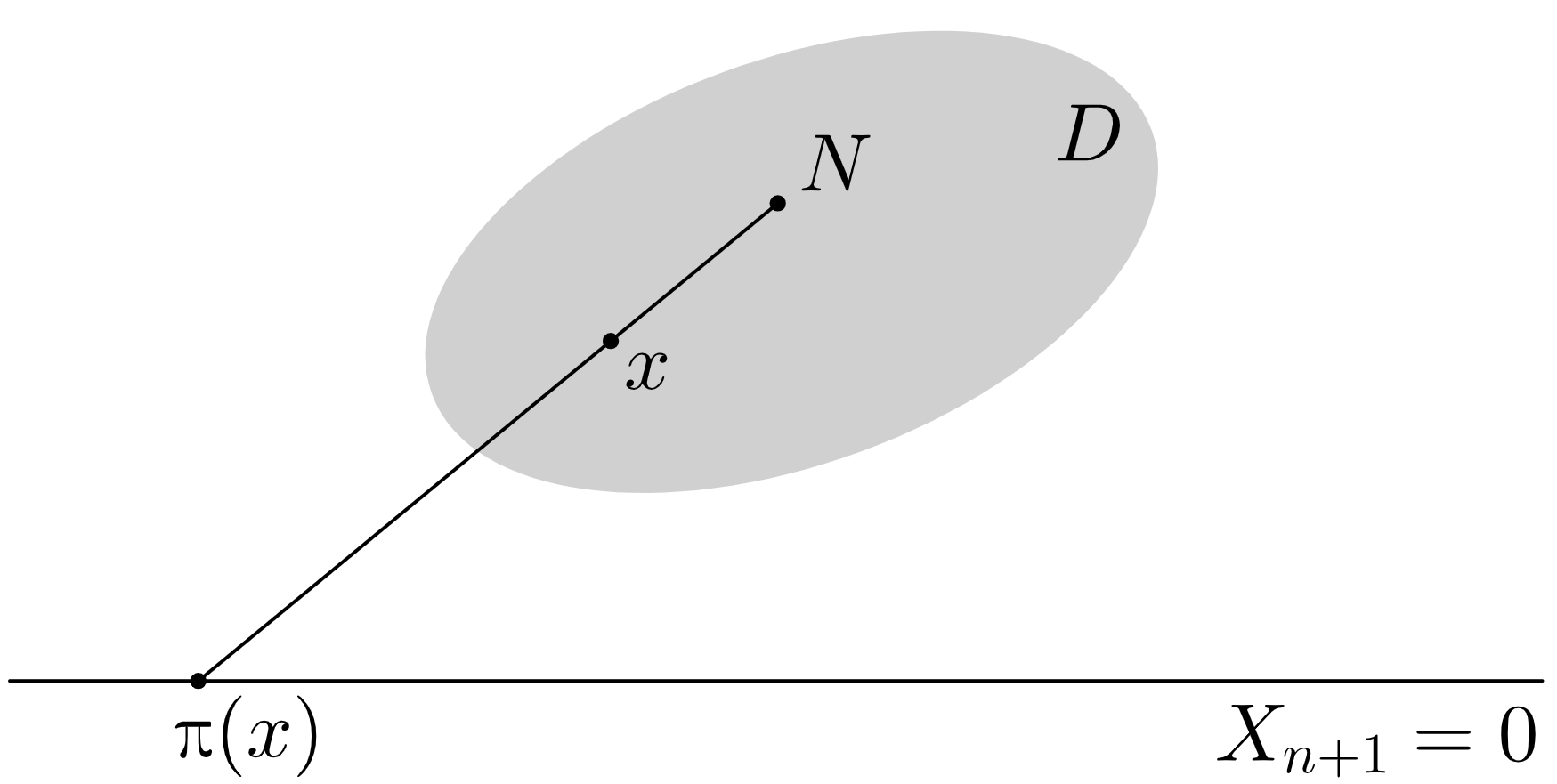}%
	}%
	\caption{Generalized stereographic projections.}
	\label{fig1}
\end{figure}

With these conventions, let us recall the standard setting for stereographic projection. For the north pole $N=(0,0,1)$, the classical stereographic projection of the extended plane $\overline{\mathbb{P}^2}$ onto the Riemann sphere $\mathbb{S}^2$ is defined as
\[
	\uppi(x)=\begin{cases}
		\left(\cfrac{2x_1}{x_1^2+x_2^2+1},\cfrac{2x_2}{x_1^2+x_2^2+1}, \cfrac{x_1^2+x_2^2-1}{x_1^2+x_2^2+1}\right) &\text{if } x=(x_1,x_2,0),\\
		(0,0,1) &\text{if } x=\infty.
	\end{cases}
\]
The chordal distance between two points $x,y \in \overline{\mathbb{P}^2} $ is given by
\[
	g(x,y)=|\uppi(x)-\uppi(y)|
	=\begin{cases}
		\cfrac{2|x-y|}{\sqrt{1+|x|^2}\sqrt{1+|y|^2}} &\text{if } x \neq \infty \neq y,\\
		\cfrac{2}{\sqrt{1+|x|^2}} &\text{if } x \neq \infty =y.
	\end{cases}
\]
Several generalizations of the classical stereographic projection are available in the literature \cite{Kar96, Krz73, Rupp28}, collectively known as \emph{generalized stereographic projections}, where a surface is projected on a plane with respect to a center of projection. In this manuscript, however, we introduce generalized projections on a unit sphere and on a plane as follows (see \cref{fig1}):
\begin{definition}\label{def1}
	Let $D \subset \mathbb{R}^{n+1}$ and let $N$ be the north pole on a unit sphere (Riemann sphere). The stereographic projection $\uppi(x)$ of a point $x \in D$ on the unit sphere is defined as the unique intersection point (other than $N$) of the unit sphere and the straight line passing through $x$ and $N$. If no such intersection point exists other than $N$, we define $\uppi(x) = N$. Moreover, if $x=N \in D$, we set $\uppi(N)=N$.
\end{definition}
\begin{definition}\label{def2}
	Let $D \subset \mathbb{R}^{n+1}$. The stereographic projection $\uppi(x)$ of a point $x \in D$ on the extended plane $\overline{\mathbb{P}^n}$ with respect to the north pole $N \notin \mathbb{P}^n$ is defined as the intersection of  $\overline{\mathbb{P}^n}$ and the straight line passing through $x$ and $N$. If $x = N \in D$, we set $\uppi(N) = \infty$. 
\end{definition}
 Nevertheless, depending on the specific application, this convention of taking $\uppi(N)=N$ and $\uppi(N)=\infty$ for the respective projections on the sphere and plane can be modified or relaxed. We emphasize that this formulation assumes neither the bijectivity of $\uppi$ nor that the north pole necessarily represents the point at infinity as it does in the classical stereographic projection. Regardless of whether a classical or a generalized framework is intended, we use the terms \emph{stereographic projection} or simply \emph{projection} throughout this manuscript, denoted by the symbol $\uppi$ when the context is unambiguous. Now, we define the density of the chordal distance as follows.
\begin{definition}
	For the stereographic projection $\uppi$ of $D\subset \mathbb{R}^{n+1}$, the \emph{density of the chordal distance} (or simply the \emph{density}) at $x \in D$  is defined as 
	\[
		\rho(x)=\lim_{\substack{y \to x \\ y \in D}}\frac{g(x,y)}{|x-y|}
		= \lim_{\substack{y \to x \\ y \in D}}\frac{|\uppi(y)-\uppi(x)|}{|y-x|}.
	\]
	If $\rho(x)$ exists at each $x\in D$, we say that the density exists for $D$. 
\end{definition}
This density has been investigated in several contexts (see, e.g., \cite[Ch.~3]{gehring-martin-palka-q.c.book}, \cite[Ch.~3]{harari-klen-vuorinen-book}, \cite{MS24}). The present study is motivated by the following two questions:
\begin{question}\label{question1}
	The density of the classical stereographic projection is given by the spherical metric $\rho(x)=2/(1+|x|^2)$. Can we characterize all densities that arise from generalized stereographic projections? Conversely, for any such prescribed density, can we construct the corresponding projections?
\end{question}
\begin{question}\label{question2}
	If $f:\Omega\to \Omega_1$ is a conformal bijection, where $\Omega, \Omega_1 \subset \mathbb{R}^{n+1}$ are domains, then the density always exists (see \cite[p.~7]{BeBook}). Conversely, for generalized stereographic projections, does the existence of the density imply conformality?
\end{question}
\noindent Although Stepanov's classical theorem \cite[p.~23]{HeinonenLec} provides a definitive answer to \cref{question2} for general functions, here we investigate the same for generalized stereographic projections.
\begin{theorem}[Stepanov’s Theorem]
	Let $\Omega \subset \mathbb{R}^n$ be open, and let
	$f: \Omega \to \mathbb{R}^m$  be a function. Then $f$ is differentiable almost everywhere in the set 
	\[
		L(f) = \left\{x \in \Omega: \limsup_{y \to x,~y\in \Omega}\frac{|f(y)-f(x)|}{|y-x|} < \infty \right\}.
	\]
\end{theorem}
Motivated by Stepanov’s theorem, we define two classes of densities arising from stereographic projections as follows:
\begin{align}
\mathfrak{D} &= \left\{ \rho : \rho(x)=\lim_{y \to x}\frac{|\uppi(y)-\uppi(x)|}{|y-x|} ~ \text{ for some $\uppi$ differentiable almost everywhere}  \right\},\label{D}\\
\mathfrak{D}^*& = \left\{ \rho : \rho(x)=\lim_{y \to x}\frac{|\uppi(y)-\uppi(x)|}{|y-x|} ~ \text{ for some differentiable } \uppi \right\}.\label{D*}
\end{align}
Now, we outline the organization of the manuscript. In \cref{section2}, we demonstrate the constructions of two generalizations of the classical stereographic projection, given in \cref{def1} and \cref{def2}. We show that for a homeomorphic projection of $D \subset \mathbb{R}^{n+1}$ on $\mathbb{P}^n$, the existence of a density is equivalent to its existence for the corresponding inverse mapping. In addition, determining the density for a projection on the Riemann sphere is equivalent to doing so for the corresponding projection on $\mathbb{P}^n$. We also prove that such a density does not exist for any $D \subset \mathbb{R}^{n+1}$ containing an open ball.

\cref{section3} examines the existence of density in $\mathbb{R}^2$. In the first part of this section, we study the stereographic image of the line $\mathbb{P}^1: X_2=0$, compute the corresponding density, and investigate the converse problem of constructing stereographic projections from a prescribed density. Although constructing explicit differentiable stereographic projections is straightforward for the density $\rho(x) = 2/(1+|x|^2)$, obtaining an elementary closed-form global solution for a general density $\rho(x)$ is typically not possible. For instance, even for the constant density $\rho(x)=2$, the solutions involve an incomplete elliptic integral of the second kind. Consequently, we approximate these projections using rational Chebyshev functions. The second part of this section focuses on the existence of density for the projection of a curve on a unit circle. Specifically, we investigate the conditions under which the density exists at the intersection point of two curves for the projection of their union on a unit circle.

\cref{section4} addresses the existence of density in $\mathbb{R}^3$ by examining the stereographic images of the plane $\mathbb{P}^2: X_3=0$. First, we deduce that the conformal stereographic images of the plane $\mathbb{P}^2$ with respect to the north pole $N=(0,0,\lambda)$, $\lambda \neq 0$, are planes parallel to $\mathbb{P}^2$ and spheres passing through $N$ with centers on the $X_3$-axis. We then prove that these conformal projections are the only differentiable stereographic projections whose density exists. Using these conformal projections, a non-differentiable stereographic projection is constructed whose density nevertheless exists. We further study the stereographic projection of the plane $\mathbb{P}^2$ on the ellipsoid $X_1^2/a^2+X_2^2/b^2+X_3^2/c^2=1$, showing that the density exists if and only if $a=b=c$.

\cref{section5} provides explicit computations of the density for the projection of a sphere on a unit sphere in $\mathbb{R}^2$ and $\mathbb{R}^3$. Moreover, a mesh-like structure is constructed whose projection has constant density.

Finally, in \cref{section6}, we study the convergence of the densities $\rho_n$ of a convergent sequence of projections $\uppi^{(n)}$. Supposing that $\uppi^{(n)}$ converges to $\uppi$ and that $\rho$ is the density of $\uppi$ (if it exists), we illustrate through several constructions that: (i) $\uppi^{(n)} \to \uppi$ with $\rho_n \to \rho$, (ii) $\uppi^{(n)} \to \uppi$ and each $\rho_n$ exists but $\rho$ does not exist, and (iii) $\uppi^{(n)} \to \uppi$ and each $\rho_n$ does not exist but $\rho$ exists. We also establish that, for projections in $\mathbb{R}^2$, the density $\rho(x)$ equals the reciprocal of the limiting radius of the circle passing through the points $x$, $y$ and the north pole, as $y \to x$.


\section{Preliminaries} \label{section2}
\subsection{Generalized stereographic projection on a unit sphere}
\begin{figure}[h]
	\centering
	
	\subfloat[$\uppi(x) \to (0,-1)$ as $x \to N(0,1)$.\label{fig2a}]{%
		\includegraphics[width=0.45\textwidth]{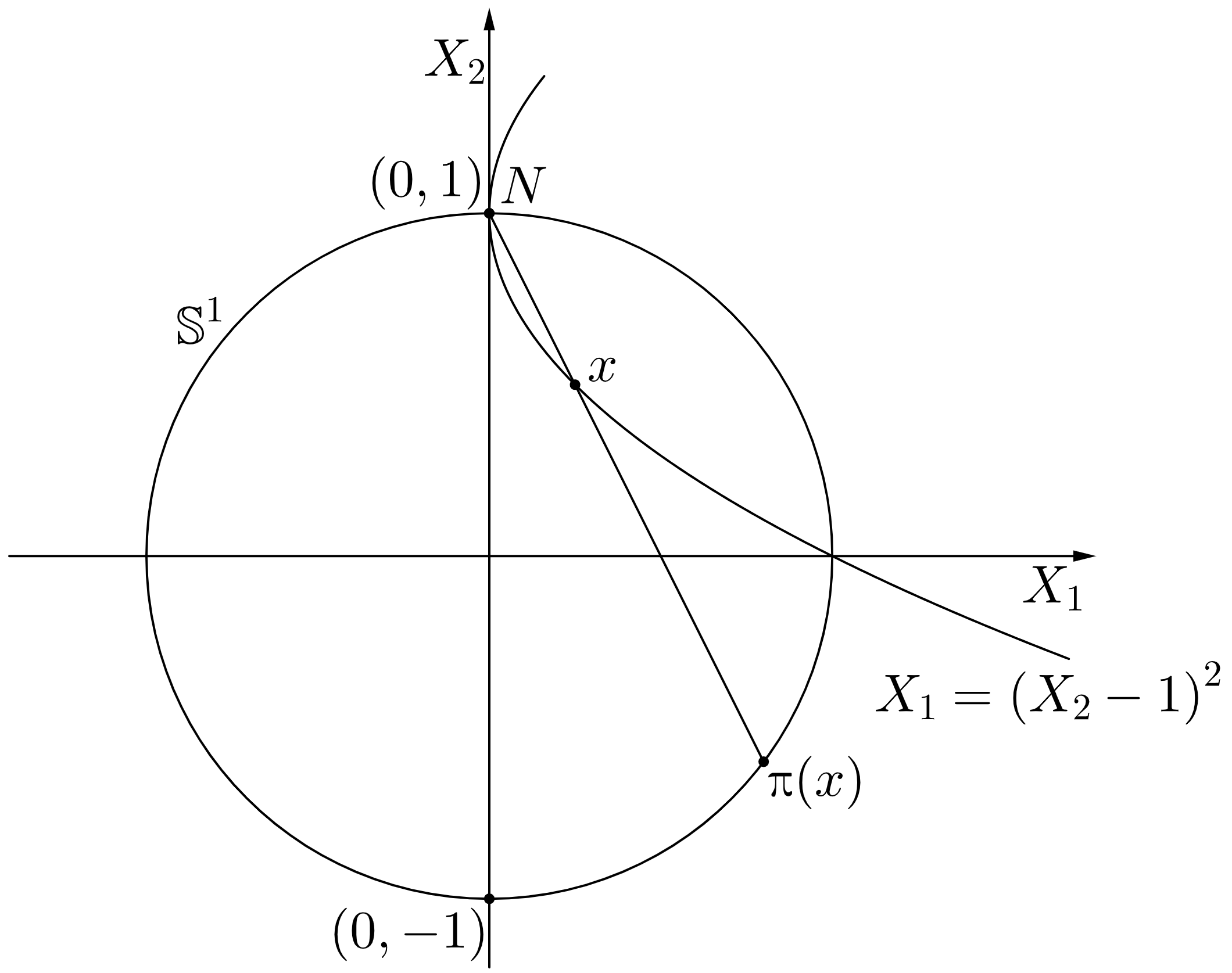}%
	}%
	\hfill 
	\subfloat[$\uppi(N)$ can be any point on $X_1^2+X_3^2=1, X_2=0$.\label{fig2b}]{%
		\includegraphics[width=0.4\textwidth]{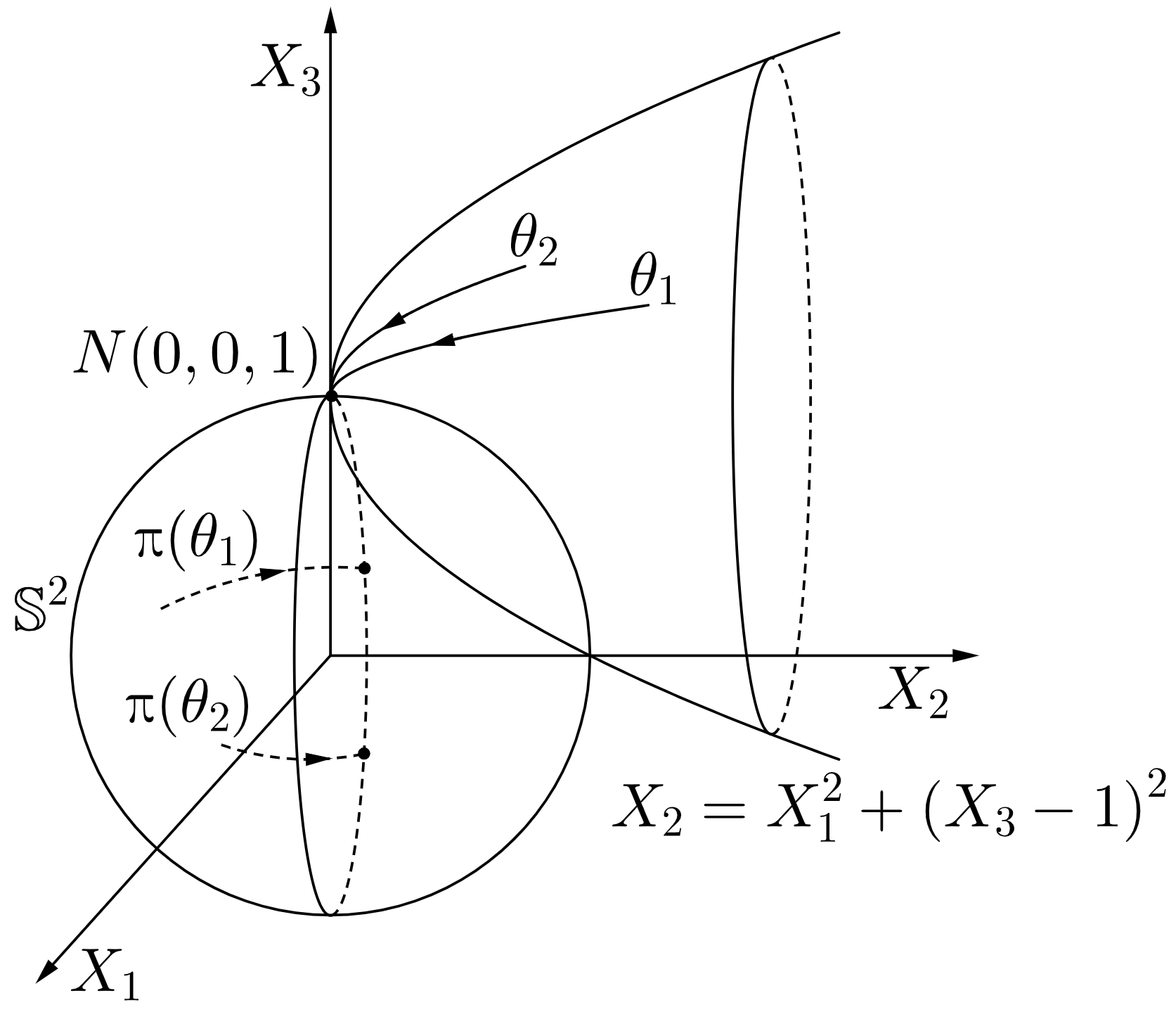}%
	}%
	
	\vspace{0.1cm} 
	
	\subfloat[Possible $\uppi(N)$ for projection of $D_1 \cup D_2$.\label{fig2c}]{%
		\includegraphics[width=0.35\textwidth]{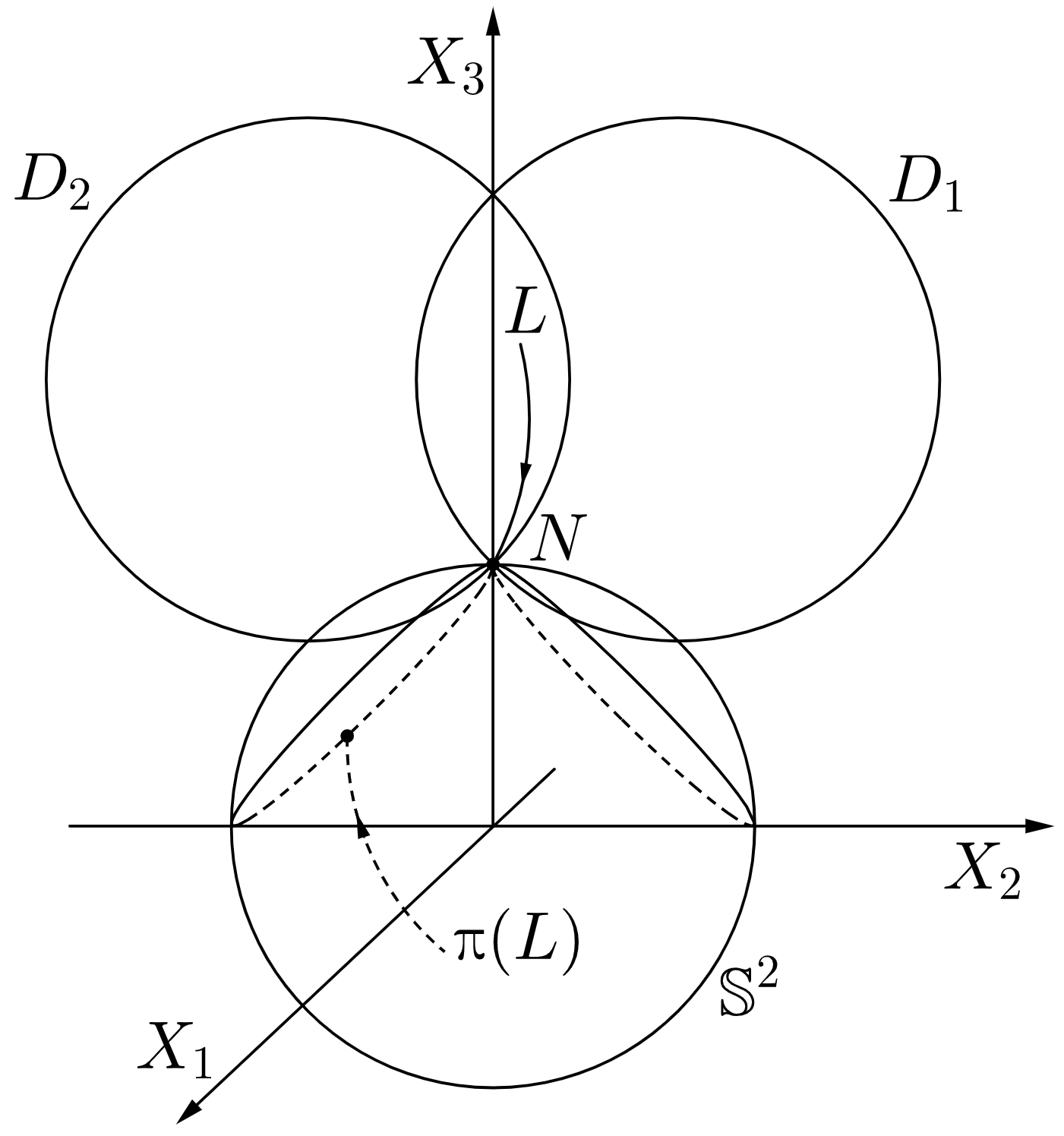}%
	}%
	\hfill 
	\subfloat[Possible images of $N$ for projection of an open set.\label{fig2d}]{%
		\includegraphics[width=0.35\textwidth]{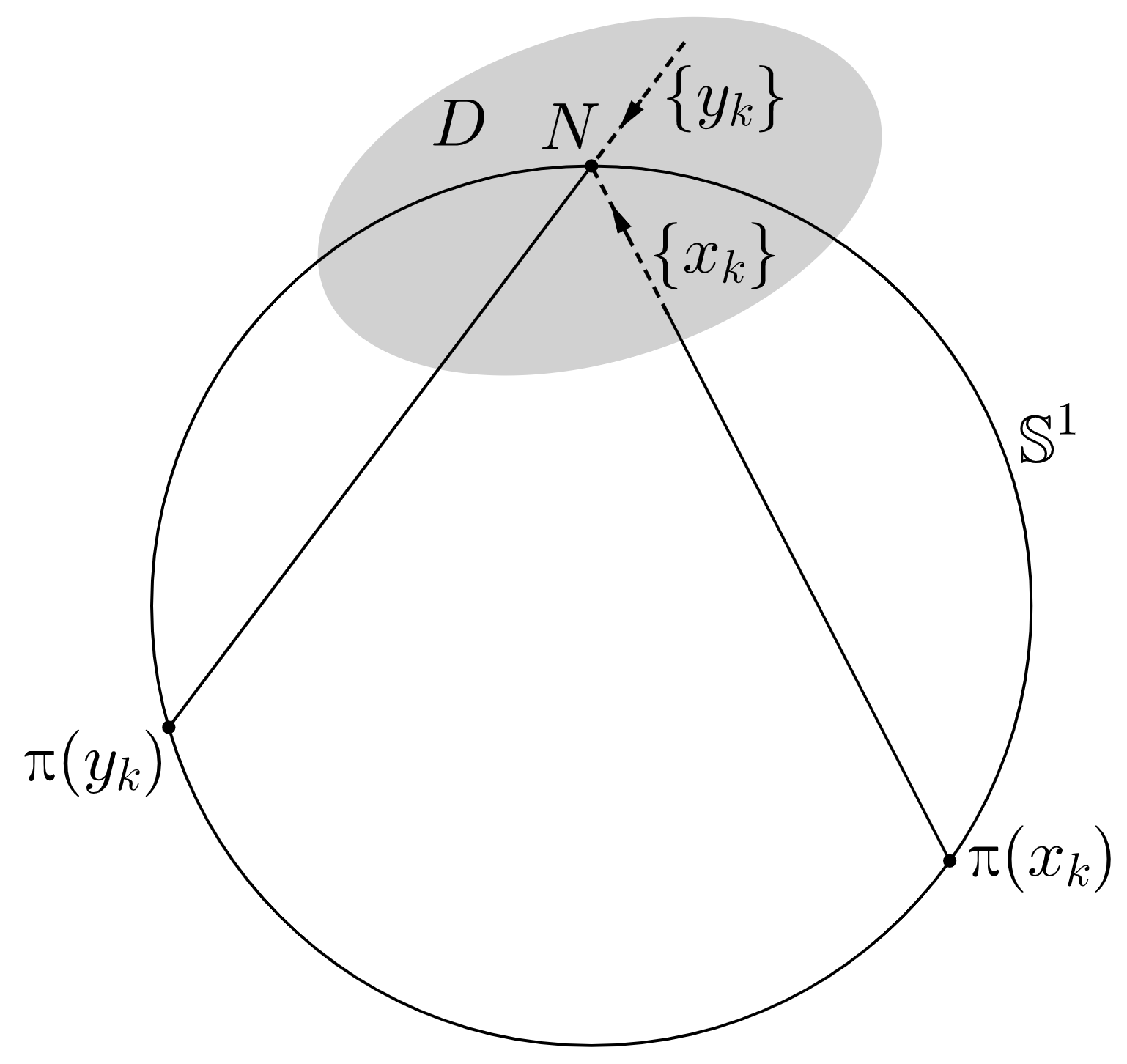}%
	}%
	
	\caption{Possible $\uppi(N)$ for various projections.}
	\label{fig2}
\end{figure}

Let $x=(x_1,x_2, \dots,x_n,x_{n+1})$ be a point in $D \subset \mathbb{R}^{n+1}$ and let $N=(\lambda_1,\lambda_2, \dots, \lambda_{n+1})$ denote the north pole on the unit sphere
\[\mathbb{S}: |X-(\lambda_1,\lambda_2, \dots, \lambda_{n+1}-1)|=1.\]
According to \cref{def1}, to determine the explicit formula for $\uppi(x)$, we write it as
\begin{equation}\label{eq2.1}
	\uppi(x)=N+t(x)(x-N),
\end{equation} 
where $t(x)$ is a real-valued function of $x$. The point $N+t(x)(x-N)$ lies on $\mathbb{S}$ when $t(x)=0$ or $t(x)=2(\lambda_{n+1}-x_{n+1})/|x-N|^2$. While the solution $t=0$ trivially corresponds to $\uppi(x)=N$, the other value of $t$ yields the stereographic projection of $x$ as
\begin{equation}\label{eq2.2}
	\uppi(x)=\begin{cases}
		N+2(\lambda_{n+1}-x_{n+1}) \cfrac{x-N}{|x-N|^2} &\text{if } x \neq N,\\
		N &\text{if } x=N \in D.
	\end{cases}
\end{equation} 
\paragraph{Chordal distance} For $x,y \in D$, the chordal distance between $x=(x_1, \dots, x_n, x_{n+1})$ and $y=(y_1, \dots, y_n, y_{n+1})$ is defined as $g(x,y)=|\uppi(x)-\uppi(y)|$. Using \eqref{eq2.2}, this chordal distance is evaluated as
\begin{subequations}\label{eq2.3}
	\begin{empheq}[left={g(x,y)=\empheqlbrace}]{alignat=2}
		&\frac{2 \left[ \sum\limits_{i=1}^{n} \left(
			\splitfrac{(y_{n+1}-\lambda_{n+1})(x_i - \lambda_i) }
			{-(x_{n+1}-\lambda_{n+1})(y_i - \lambda_i)}
			\right)^2 \right]^{1/2}}{|x - N||y - N|} 
		&&\quad \text{if } x \neq N \neq y, \label{eq2.3a} \\[1ex]
		&\frac{2|x_{n+1}-\lambda_{n+1}|}{|x - N|} 
		&&\quad \text{if } x \neq N = y \in D. \label{eq2.3b}
	\end{empheq}
\end{subequations}
\paragraph{Choice of the convention $\uppi(N)=N$} It is not immediately obvious from \eqref{eq2.1} that $\uppi(N)=N$ when $N \in D$. In the following examples, we look at several scenarios to explore the possible images of $N$ when it belongs to $D$. These cases demonstrate that setting $\uppi(N)=N$ is the most consistent choice in general. 
\begin{example}
	Consider the stereographic projection of the parabola $D: X_1=(X_2-1)^2$ on $\mathbb{S}^1$ with respect to the north pole $N=(0,1)$; see \cref{fig2a}. For any point $x=(x_1,x_2) \in D \setminus \{N\}$, a direct calculation yields
	\[
	\uppi(x) = \left( -\frac{2(x_2-1)^3}{(x_2-1)^2+(x_2-1)^4}, \, 1 - \frac{2(x_2-1)^2}{(x_2-1)^2+(x_2-1)^4} \right).
	\]
	Taking the limit as $x \to N$ (i.e., $x_2 \to 1$) shows that $\lim_{x_2 \to 1} \uppi(x) = (0,-1)$. This implies that setting $\uppi(N) = (0,-1)$ would make the projection $\uppi$ continuous at $N$, whereas our general convention of $\uppi(N) = N$ introduces a discontinuity. Although this specific case might suggest avoiding the definition $\uppi(N) = N$, the situation changes significantly in \(\mathbb{R}^3\), as illustrated in the next example.
\end{example}
\begin{example}\label{example2.2}
	Consider the paraboloid $D : X_2=X_1^2+(X_3-1)^2$ and the stereographic projection of $D$ on $\mathbb{S}^2$ with respect to the north pole $N=(0,0,1)$; see \cref{fig2b}. For $r>0$ and $0 \leq \theta < 2\pi$, the image of a point $x=(r\cos\theta,r^2, 1+r \sin \theta) \in D \setminus \{N\}$ under the projection is given by
	\[\uppi(x)=\left(-\frac{\sin2\theta}{1+r^2},-\frac{2r\sin\theta}{1+r^2}, 1-\frac{2\sin^2\theta}{1+r^2}\right).\] 
	For a fixed angle $\theta$, taking the limit as $r \to 0$ yields $\lim_{r\to 0}\uppi(x) = (-\sin2\theta,0, \cos2\theta)$. Thus, any point on the great circle $X_1^2+X_3^2=1, X_2=0$ of $\mathbb{S}^2$ could be realized as a possible value for $\uppi(N)$. This demonstrates that no single choice for $\uppi(N)$ can make the mapping continuous at $N$.
\end{example}

\begin{example}
	We analyze the projection of $D=D_1\cup D_2$ on $\mathbb{S}^2$ with respect to the north pole $N=(0,0,1)$, where $D_1$ and $D_2$ are spheres defined by
	\begin{align*}
		D_1&:X_1^2+\left(X_2-\frac{1}{\sqrt{2}}\right)^2+\left(X_3-1-\frac{1}{\sqrt{2}}\right)^2=1,\\
		D_2&:X_1^2+\left(X_2+\frac{1}{\sqrt{2}}\right)^2+\left(X_3-1-\frac{1}{\sqrt{2}}\right)^2=1;
	\end{align*}
	see \cref{fig2c}. Similar to \cref{example2.2}, if a sequence of points on $D_1$ converges to $N$, then any point on the circle formed by the intersection of $\mathbb{S}^2$ with the plane $X_2+X_3=1$ (which is the tangent plane to $D_1$ at $N$) could be a choice for $\uppi(N)$. Similarly, for a sequence of points on $D_2$ converging to $N$, any point on the circle given by the intersection of $\mathbb{S}^2$ with the plane $-X_2+X_3=1$ could be a possible image of $N$. Since both of these circles intersect at $N$, setting $\uppi(N)=N$ ensures consistency across both components. Moreover, if a sequence of points $\{x_k\}\subset D_1 \cap D_2$ converges to $N$, the image sequence $\{\uppi(x_k)\}$ also converges to $N$.
\end{example} 
\begin{example}
	Let $N=(0,1)$ be the north pole on $\mathbb{S}^1$, and let $D \subset \mathbb{R}^2$ be an open set containing $N$; see \cref{fig2d}. Consider a sequence of collinear points $\{x_k\} \subset D$ that converges to $N$. Because all points in $\{x_k\}$ lie on a single line passing through $N$, they map to a single point on $\mathbb{S}^1$. One could choose this point as a possible image of $N$; however, by varying the direction of the line, one can construct many such sequences in $D$, each yielding a distinct possible image for $N$. To resolve this ambiguity, we define $\uppi(N)=N$.
\end{example}
\subsection{Generalized stereographic projection on extended plane}
Let $D \subset \mathbb{R}^{n+1}$, and let $x=(x_1, \dots, x_n, x_{n+1}) \in D$. Let $N=(\lambda_1, \dots, \lambda_{n+1})$ with $\lambda_{n+1} \neq 0$ denote the north pole. According to \cref{def2}, the stereographic projection of $x$ on the extended plane $\overline{\mathbb{P}^n}$ is given by
\begin{align}\label{eq2.4}
	\uppi(x)=\begin{cases}
		N-\cfrac{\lambda_{n+1}}{x_{n+1}-\lambda_{n+1}}(x-N) &\text{if } x_{n+1} \neq \lambda_{n+1},\\
		\infty &\text{if } x_{n+1} = \lambda_{n+1}.
	\end{cases}
\end{align} 
\paragraph{Chordal distance} For $x,y \in D$, the chordal distance between $x=(x_1,\ldots,x_n,x_{n+1})$ and $y=(y_1,\dots,y_n,y_{n+1})$ corresponding to the stereographic projection in \eqref{eq2.4} is defined and evaluated as 
\[
\begin{aligned}
	g(x,y) &= |\uppi(x)-\uppi(y)| \\
	&= \begin{cases}
		\cfrac{|\lambda_{n+1}|\left[\sum\limits_{i=1}^{n}\left(\splitfrac{(y_{n+1}-\lambda_{n+1})(x_i-\lambda_i)}{-(x_{n+1}-\lambda_{n+1})(y_i-\lambda_i)}\right)^2\right]^{1/2}}{|x_{n+1}-\lambda_{n+1}||y_{n+1}-\lambda_{n+1}|} &\text{if } x_{n+1} \neq \lambda_{n+1} \neq y_{n+1},\\[1ex]
		\infty &\text{if } x_{n+1} = \lambda_{n+1} \neq y_{n+1}.
	\end{cases}
\end{aligned}
\]

\subsection{Properties of the density} 
In this subsection, we present several basic properties regarding the existence of the density. 
\begin{proposition}\label{proposition2.1}
	Let $\uppi: \mathbb{P}^n \to D$ be a homeomorphic stereographic projection. Then the density exists for $\uppi$ if and only if it exists for $\uppi^{-1}$, provided the densities are non-zero and finite. Furthermore, the densities are the reciprocals of one another.  
\end{proposition}
	\begin{proof} For $x,y \in \mathbb{P}^n$, suppose we have
	$$ \lim_{y \to x}\cfrac{|\uppi(y)-\uppi(x)|}{|y-x|}=M,~ 0<M<\infty. $$
	Because $\uppi$ is a homeomorphism, letting $\uppi(x)=u$ and $\uppi(y)=v$ yields
	$$ \lim_{\uppi^{-1}(v) \to \uppi^{-1}(u)}\cfrac{|v-u|}{|\uppi^{-1}(v)-\uppi^{-1}(u)|}=M.$$
	By continuity of $\uppi$, we have $v\to u$ when $\uppi^{-1}(v) \to \uppi^{-1}(u)$. Thus,
	$$ \lim_{v\to u}\cfrac{|\uppi^{-1}(v)-\uppi^{-1}(u)|}{|v-u|}=\cfrac{1}{M}.$$
	The converse follows in a similar way.
\end{proof}
\begin{proposition}
	Let $\uppi^{\mathbb{S}}$ and $\uppi^{\mathbb{P}^n}$ denote the stereographic projections of $D \subset \mathbb{R}^{n+1}$ on $\mathbb{S} :|X-(\lambda_1,\dots,\lambda_n, \lambda_{n+1}-1)|=1$ and $\mathbb{P}^n : X_{n+1}=0$, respectively, with respect to the same north pole $N=(\lambda_1,\dots,\lambda_n,\lambda_{n+1})$ with $\lambda_{n+1}\neq 0$. Then the existence of the density (non-zero and finite) at $x \in D$ for the map $\uppi^{\mathbb{S}}$ is equivalent to that for $\uppi^{\mathbb{P}^n}$, provided both $\uppi^{\mathbb{S}}$ and $\uppi^{\mathbb{P}^n}$ are continuous at $x$.
\end{proposition}
\begin{proof}
	For $x \in \mathbb{R}^{n+1}$, let $I$ be the inversion with respect to the sphere $S: |X-N|=\sqrt{2|\lambda_{n+1}|}$, defined by
	\[
	I(x)=N+2|\lambda_{n+1}|\frac{x-N}{|x-N|^2}.
	\]
	For $x \in D$, using \eqref{eq2.2} and \eqref{eq2.4} along with the definition of $I$, we obtain
	\[
	\uppi^{\mathbb{P}^n}(x)=\begin{cases}
		I(\uppi^{\mathbb{S}}(x)) &\text{if } \lambda_{n+1} > 0,\\
		I(2N-\uppi^{\mathbb{S}}(x)) &\text{if } \lambda_{n+1} < 0.
	\end{cases}
	\]
	For $\lambda_{n+1}>0$, evaluation of the density gives
	\begin{align}
		\lim_{y \to x} \frac{|\uppi^{\mathbb{P}^n}(y)-\uppi^{\mathbb{P}^n}(x)|}{|y-x|}\nonumber
		=&\lim_{y \to x} \frac{|I(\uppi^{\mathbb{S}}(y))-I(\uppi^{\mathbb{S}}(x))|}{|y-x|}\nonumber\\
		=&\lim_{\uppi^{\mathbb{S}}(y) \to \uppi^{\mathbb{S}}(x)} \frac{|I(\uppi^{\mathbb{S}}(y))-I(\uppi^{\mathbb{S}}(x))|}{|\uppi^{\mathbb{S}}(y)-\uppi^{\mathbb{S}}(x)|} \times \lim_{y \to x} \frac{|\uppi^{\mathbb{S}}(y)-\uppi^{\mathbb{S}}(x)|}{|y-x|}.\label{eq2.5}
	\end{align}	
	The first limit on the right-hand side of \eqref{eq2.5} is obtained by changing variables using the continuity of $\pi ^{\mathbb{S}}$, and it exists because $I$ is conformal. Therefore, the density exists for $\uppi^{\mathbb{S}}$ if and only if it exists for $\uppi^{\mathbb{P}^n}$, provided the densities are non-zero and finite. A similar verification for $\lambda_{n+1}<0$ establishes the desired equivalence.
\end{proof}
\begin{proposition}
	The density does not exist for the projection of an open ball in $\mathbb{R}^{n+1}$ on the Riemann sphere $\mathbb{S}^n$ with respect to the north pole $N=(0,\dots,0,1)$.
\end{proposition}
\begin{proof}
	Suppose $x=(x_1,\dots,x_n,x_{n+1})$ is a point in the open ball such that $x \neq N$. We show that the density $\rho$ at $x$ takes distinct values along different straight lines passing through $x$. Let
	\begin{equation}\label{eq2.6}
		\frac{X_1-x_1}{l_1}=\dots=\frac{X_n-x_n}{l_n}=\frac{X_{n+1}-x_{n+1}}{l_{n+1}}
	\end{equation} 
	be a line passing through $x$ with direction cosines $l_1, \dots,l_n,l_{n+1}$, and let $y=(x_1+tl_1,\dots,x_{n+1}+tl_{n+1}), t \in \mathbb{R}$ be a point on this line. Using \eqref{eq2.3a}, we obtain
	\[
	g(x,y)=\frac{2}{|x-N||y-N|}\left(\sum_{i=1}^{n}\big[l_{n+1}x_i+l_i(1-x_{n+1})\big]^2t^2\right)^{1/2},
	\]
	and
	\[
	|x-y|=\left(\sum_{i=1}^{n+1}l_i^2t^2\right)^{1/2}.
	\]
	Thus, the density at $x$ along the straight line \eqref{eq2.6} is given by
	\begin{equation}\label{eq2.7}
		\rho(x)=\lim_{y \to x}\frac{g(x,y)}{|x-y|}=\frac{2}{|x-N|^2}\left(\sum_{i=1}^{n}\big[l_{n+1}x_i+l_i(1-x_{n+1})\big]^2\right)^{1/2},
	\end{equation}
	which depends on the direction cosines of the straight line. This completes the proof.
\end{proof}
\begin{remark} 
The density at $x$ along any straight line lying in the plane $X_{n+1}=x_{n+1}$ is independent of its direction cosines; in this case, \eqref{eq2.7} reduces to $\rho(x)=2|1-x_{n+1}|/|x-N|^2$. Moreover, the density at $x$ along the line $\overline{Nx}$ is zero.
\end{remark}
\section{Existence of density in $\mathbb{R}^2$}\label{section3}
\subsection{Stereographic projection of $\mathbb{P}^1$}\label{subsection3.1}
In this subsection, we evaluate the density of a stereographic projection of $\mathbb{P}^1: X_2=0$, and conversely analyze the possible stereographic images of $\mathbb{P}^1$ corresponding to a prescribed density. Throughout this subsection,  we fix the north pole as $N=(0,1)$. 

\begin{figure}[h]
	\centering
	\includegraphics[width=0.4\textwidth]{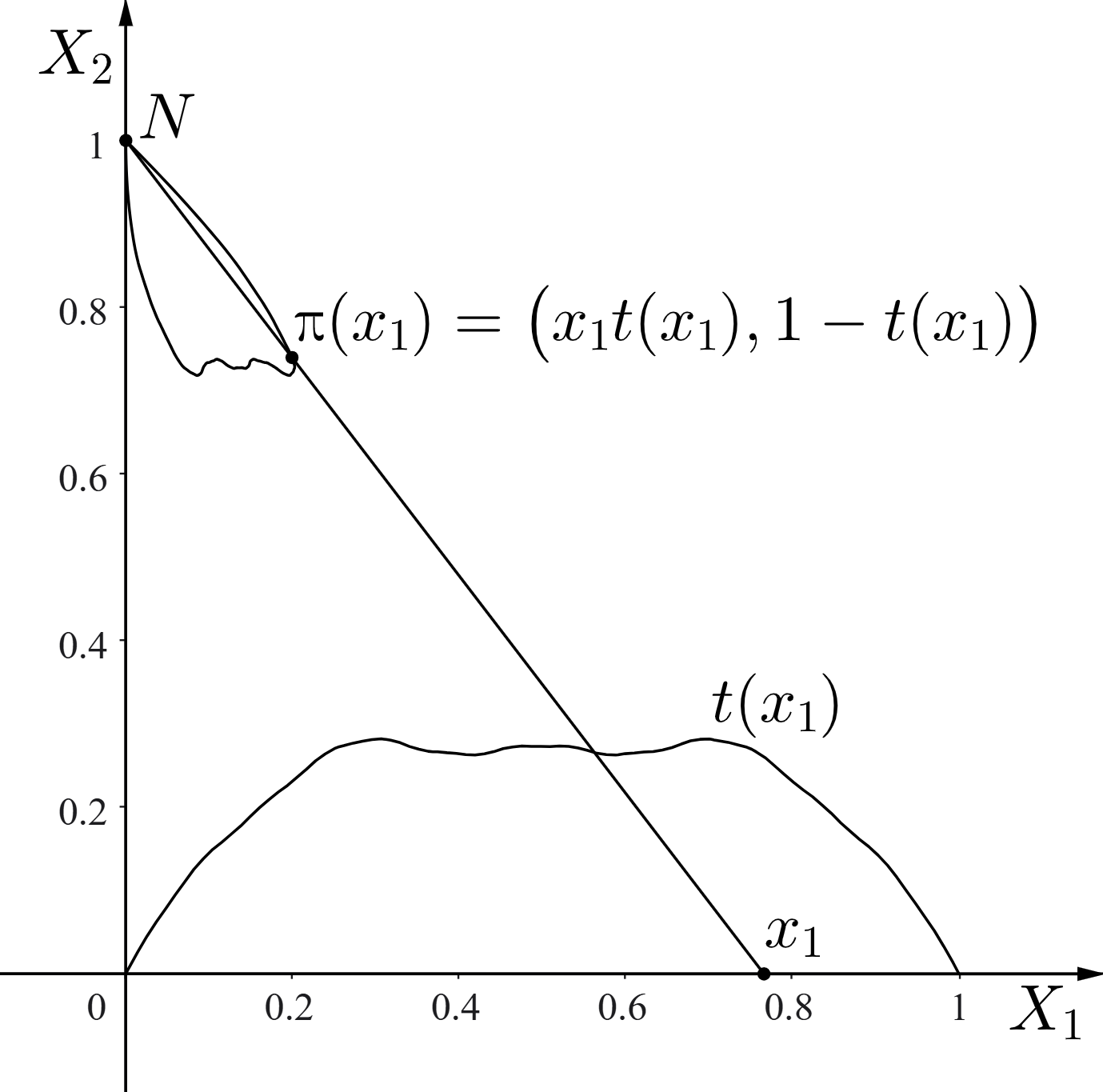}
	\caption{Density exists for $\uppi(x)=(x_1 t(x_1), 1-t(x_1))$, where $ x_1 \in [0,1]$ and $t(x_1)=\sum_{n=0}^{\infty} \sin(3^n \pi x_1)/2^n3^n\pi$.}
	\label{fig3}
\end{figure}

Let $x=(x_1,0) \in \mathbb{P}^1$, and let $\uppi$ be a differentiable stereographic projection of $\mathbb{P}^1$ given by 
\[
\uppi(x)=(0,1)+t(x_1)\big[(x_1,0)-(0,1)\big]=\big(x_1t(x_1),1-t(x_1)\big).
\]
Here, the differentiability of $\uppi$ means that both of its component functions are differentiable. The density of the chordal distance is then evaluated as
\begin{equation}\label{eq3.1}
	\rho(x)=\lim_{y \to x}\frac{|\uppi(y)-\uppi(x)|}{|y-x|}=\sqrt{\big(t(x_1)+x_1t'(x_1)\big)^2+t'(x_1)^2}.
\end{equation}
The following construction discusses one such stereographic projection and its density.
\begin{construction}
	Consider the Weierstrass function 
	\[
	W(x_1)=\sum_{n=0}^{\infty}\frac{1}{2^n} \cos(3^n \pi x_1)
	\]
	and its integral, given by
	\[
	t(x_1) = \int_{0}^{x_1}W(u)\,du = \sum_{n=0}^{\infty}\frac{1}{2^n 3^n \pi} \sin(3^n \pi x_1).
	\]
	Construct the stereographic projection of the line segment joining the points $A=(0,0)$ and $B=(1,0)$ as
	\[
	\uppi(x)=(x_1 t(x_1), 1-t(x_1)), ~ x_1 \in [0,1];
	\] 
	see \cref{fig3}. Using \eqref{eq3.1}, the density is obtained as
\[
\rho(x) = \sqrt{\big(t(x_1)+x_1W(x_1)\big)^2 + W(x_1)^2}.
\]
At the boundary points of the interval $[0,1]$, we have $\lim_{x_1 \to 0^+}\rho(x)=2$ and $\lim_{x_1 \to 1^-}\rho(x)=2\sqrt{2}$.
Note that $\uppi(A)=N=\uppi(B)$. We now examine the inverse stereographic projections corresponding to $x_1 \in [0,a]$ for $a<1$ and $x_1 \in [b,1]$ for $b>0$. According to \cref{def2}, although $\uppi^{-1}(N)=\infty$, setting $\uppi^{-1}(N)=A$ and $\uppi^{-1}(N)=B$ for the respective localized inverse projections implies, by \cref{proposition2.1}, that the densities for $\uppi^{-1}$ at $N$ are $1/2$ and $1/(2\sqrt{2})$, respectively.
\end{construction}
We now address the converse problem of constructing possible stereographic projections of $\mathbb{P}^1$ for a given density $\rho$. Specifically, we consider the class of densities $\mathfrak{D}^*$ defined in \eqref{D*}. Using \eqref{eq3.1}, this class is expressed as
\begin{equation}\label{eq3.2-1}
\mathfrak{D}^* = \left\{ \rho : \rho(x) = \sqrt{\big(t(x_1) + x_1 t'(x_1)\big)^2 + t'(x_1)^2} ~ \text{ for some differentiable function } t(x_1) \right\}.
\end{equation}
Before discussing the converse problem, we establish a lower bound for densities $\rho \in \mathfrak{D}^*$ in the following result.
\begin{proposition}\label{proposition3.1}
	Any $\rho \in \mathfrak{D}^*$ satisfies the inequality $\rho(x) \geq |t(x_1)|/\sqrt{x_1^2+1}$, where $x=(x_1,0) \in \mathbb{P}^1$. In particular, equality is attained when $t(x_1)=K/\sqrt{x_1^2+1}$, where $K$ is a constant.
\end{proposition}
\begin{proof}
	We write $\rho(x) = \sqrt{(t(x_1) + x_1 t'(x_1))^2 + t'(x_1)^2}$ as
	\begin{equation}\label{eq3.3}
		t'=\frac{-x_1t\pm\sqrt{(x_1^2+1)\rho^2-t^2}}{x_1^2+1}.
	\end{equation}
	Requiring a non-negative discriminant yields the desired inequality $\rho(x) \geq |t(x_1)|/\sqrt{x_1^2+1}$.
	
	For the case of equality, substituting $\rho(x)=|t(x_1)|/\sqrt{x_1^2+1}$ in \eqref{eq3.3} yields $t'=-x_1t/(x_1^2+1)$, which admits the solution $t(x_1)=K/\sqrt{x_1^2+1}$, where $K$ is an arbitrary constant.
\end{proof} 
Now, we describe the construction of steregraphic projections for a prescribed density. Given any $\rho \in \mathfrak{D}^*$, the solutions to the differential equation
\begin{equation}\label{eq3.2}
	(t+x_1t')^2+(t')^2=\rho^2
\end{equation}
yield the differentiable projections of $\mathbb{P}^1$ having density $\rho$. It is not always possible to obtain an elementary solution for an arbitrary $\rho \in \mathfrak{D}^*$. To demonstrate this, we substitute $u=t\sqrt{x_1^2+1}$ in \eqref{eq3.3}, which yields
\[
u'=\pm \frac{\sqrt{(x_1^2+1)^2\rho^2-u^2}}{x_1^2+1}.
\] 
Upon integration, the general solution is obtained implicitly as
\begin{equation}\label{eq3.4}
	\int\frac{du}{\sqrt{(x_1^2+1)^2\rho^2-u^2}}=\pm\tan^{-1}(x_1)+K,
\end{equation}
where $K$ is an arbitrary constant. Here, we restrict our discussion to the cases where $\rho(x_1)=2/(1+x_1^2)$ yields an elementary closed-form solution, but $\rho(x_1)=2$ does not.

 \subsubsection{Construction of $\uppi(x)$ for $\rho(x)=2/(1+|x|^2)$}\label{subsubsection3.1.1}
To construct a stereographic projection of $\mathbb{P}^1$ possessing the density $\rho(x_1)=2/(1+x_1^2)$ for $x_1 \in \mathbb{R}$, we first solve the differential equation 
\begin{equation}\label{eq3.5}
	(t+x_1t')^2+(t')^2=\frac{4}{(1+x_1^2)^2}.
\end{equation}
For this specific choice of $\rho(x_1)$, the general solution in \eqref{eq3.4} reduces to
\[
u(x_1) = 2\sin(K \pm \tan^{-1}x_1),
\]
where $K$ is an arbitrary constant. Using the substitution $u=t\sqrt{x_1^2+1}$, the solution to \eqref{eq3.5} is expressed as
\[
t(x_1) = \frac{2}{1+x_1^2}\big[\sin(K) \pm x_1\cos(K)\big].
\]
This yields the desired projection
\begin{equation}\label{eq3.6}
	\uppi(x) = (x_1t, 1-t) = \left( \frac{2x_1}{1+x_1^2}\big[\sin(K) \pm x_1\cos(K)\big], \, 1 - \frac{2}{1+x_1^2}\big[\sin(K) \pm x_1\cos(K)\big] \right).
\end{equation}
Geometrically, \eqref{eq3.6} represents a family of unit circles of the form
\begin{equation}\label{eq3.7-1}
	(X_1 \mp \cos K)^2+(X_2-(1-\sin K))^2=1,
\end{equation}
each of which is a differentiable stereographic image of the extended line $\overline{\mathbb{P}^1}$ with respect to the north pole $N=(0,1)$ and possesses the density $2/(1+x_1^2)$. Note that the envelope of the family \eqref{eq3.7-1} is given by $X_1^2+(X_2-1)^2=4$; hence, the semicircles 
\begin{equation}\label{eq3.8-1}
	X_2=1 \pm \sqrt{4-X_1^2}
\end{equation}
are also differentiable stereographic images of $\overline{\mathbb{P}^1}$ having the same density. Indeed, the projections of $\mathbb{P}^1$ on the semicircles in \eqref{eq3.8-1} correspond to $t=\mp 2/ \sqrt{1+x_1^2}$ which satisfies the ODE \eqref{eq3.5}. Furthermore, the concatenation of suitable arcs of the circles in \eqref{eq3.7-1} and the semicircles in \eqref{eq3.8-1} produces differentiable stereographic images of $\overline{\mathbb{P}^1}$ possessing the density $2/(1+x_1^2)$. For example, one such concatenation is given by
\[
D=\left\{(x_1,x_2): x_2=1-\sqrt{4-x_1^2}, ~ x_1 \leq 0\right\} \cup \left\{(x_1,x_2): x_1=\sqrt{1-x_2^2}\right\}.
\]
\paragraph{Non-differentiable projections for $\rho(x)=2/(1+|x|^2)$} By using the differentiable projections in \eqref{eq3.6}, it is possible to construct non-differentiable projections of $\mathbb{P}^1$ that retain the same density. The following construction provides one such example.
\begin{construction}
	Consider two circles from the family \eqref{eq3.6}:
	\begin{align*}
		D_1 &: \left(X_1-\frac{1}{\sqrt{2}}\right)^2+\left(X_2-\left(1-\frac{1}{\sqrt{2}}\right)\right)^2=1,\\
		D_2 &: \left(X_1+\frac{1}{\sqrt{2}}\right)^2+\left(X_2-\left(1-\frac{1}{\sqrt{2}}\right)\right)^2=1.
	\end{align*}
	Let $A = (\sqrt{2},1) \in D_1$ and $B = (-\sqrt{2},1) \in D_2$, and let $P = (0,1-\sqrt{2})$ be their point of intersection. Consider the circular arcs $\wideparen{AP} \subset D_1$ and $\wideparen{PB} \subset D_2$ that do not contain the north pole $N=(0,1)$. With respect to the north pole $N=(0,1)$, the stereographic projection $\uppi: \mathbb{P}^1 \to \wideparen{AP} \cup \wideparen{PB}$ is not differentiable at $(0,0)$, but it has the density $2/(1+x_1^2)$ for all $(x_1,0)\in \mathbb{P}^1$.
\end{construction}

\subsubsection{Construction of $\uppi(x)$ for $\rho(x)=2$}\label{subsection3.1.2}
For the density $\rho(x)=2$, the ODE \eqref{eq3.2} can be written in the following equivalent forms:
\begin{align}
	(t+x_1t')^2+(t')^2=4,\label{eq3.7}\\
	(x_1^2+1)(t')^2+2x_1tt'+t^2-4=0,\nonumber\\
	t'=\frac{-x_1t\pm\sqrt{4(x_1^2+1)-t^2}}{x_1^2+1}.\label{eq3.9}
\end{align}
From \eqref{eq3.7}, we adopt the parametrization 
\begin{equation}\label{parametrization}
	t+x_1t'=2 \cos\theta, ~ t'=2 \sin\theta,
\end{equation} which yields the linear first-order differential equation
\[
\frac{dx_1}{d\theta}+\frac{x_1}{2}\cot \theta=-\frac{1}{2}.
\]
The solution to this equation is given by
\begin{align}
	x_1&=\frac{1}{\sqrt{|\sin\theta|}}\left(K-\frac{1}{2}\int\sqrt{|\sin \theta|} \,d\theta\right),\label{eq3.10}\\
	&=\frac{1}{\sqrt{|\sin\theta|}}\left(K+\int\sqrt{|1-2\sin^2u|} \, du\right) \quad \text{for } u=\frac{\pi}{4}-\frac{\theta}{2},\nonumber
\end{align}
where $K$ is an arbitrary constant. This solution contains an incomplete elliptic integral of the second kind; consequently, an elementary closed-form solution of \eqref{eq3.7} is unattainable, except for the trivial constant solutions $t(x_1) = \pm 2$. Hence, we intend to approximate the non-constant solutions both locally and globally. 

Using a power series solution of \eqref{eq3.9} with a suitable initial condition $t(x_0)=t_0$, one can obtain a local approximation of the projection of $\mathbb{P}^1$ that has the density $\rho(x)=2$. We now discuss the global approximation.

Given the initial condition $t(0) = t_0$, \cref{proposition3.1} restricts the choice of $t_0$ to $-2 \leq t_0 \leq 2$. Through the point $(0,t_0)$, the ODE \eqref{eq3.9} admits two distinct solution curves, as depicted in \cref{fig4a}. We approximate them using rational Chebyshev functions over the interval $(-\infty,\infty)$; see Appendix~\ref{appA} for explicit details. For our numerical implementation, we choose the initial condition $t(0)=0.5$ and denote the corresponding solution curves by $t^+(x_1)$ and $t^-(x_1)$, which have positive and negative slopes at $(0,0.5)$, respectively. The sequence of rational Chebyshev approximations $\{t^+_n(x_1)\}$ converging to $t^+(x_1)$ (see \cref{fig4b}) is given by
\begin{align*}
	t^+_1(x_1) &= 0.5+1.93649\frac{x_1}{\sqrt{x_1^2+1}}, \\
	t^+_2(x_1) &= 0.285714 + 1.77741\frac{x_1}{\sqrt{x_1^2+1}} - 0.214286\frac{x_1^2-1}{x_1^2+1}, \\
	t^+_3(x_1) &= 0.282309 + 1.86382\frac{x_1}{\sqrt{x_1^2+1}} - 0.217691\frac{x_1^2-1}{x_1^2+1} - 0.0242255\frac{x_1(x_1^2-3)}{(x_1^2+1)^{3/2}}, \\
	t^+_4(x_1) &= 0.271507 + 1.86577\frac{x_1}{\sqrt{x_1^2+1}} - 0.225893\frac{x_1^2-1}{x_1^2+1} + 0.0148526\frac{x_1(x_1^2-3)}{(x_1^2+1)^{3/2}} \\
	&\quad + 0.00260031\frac{x_1^4-6x_1^2+1}{(x_1^2+1)^2},\\
	&\vdots
\end{align*}
and the sequence $\{t^-_n(x_1)\}$ converging to $t^-(x_1)$ is given by
\begin{align*}
	t^-_1(x_1) &=  0.5-1.93649\frac{x_1}{\sqrt{x_1^2+1}}, \\
	t^-_2(x_1) &= 0.285714 - 1.77741\frac{x_1}{\sqrt{x_1^2+1}} - 0.214286\frac{x_1^2-1}{x_1^2+1}, \\
	t^-_3(x_1) &= 0.282309 - 1.86382\frac{x_1}{\sqrt{x_1^2+1}} - 0.217691\frac{x_1^2-1}{x_1^2+1} + 0.0242255\frac{x_1(x_1^2-3)}{(x_1^2+1)^{3/2}}, \\
	t^-_4(x_1) &= 0.271507 - 1.86577\frac{x_1}{\sqrt{x_1^2+1}} - 0.225893\frac{x_1^2-1}{x_1^2+1} - 0.0148526\frac{x_1(x_1^2-3)}{(x_1^2+1)^{3/2}} \\
	&\quad + 0.00260031\frac{x_1^4-6x_1^2+1}{(x_1^2+1)^2},\\
	&\vdots
\end{align*}
We refer the reader to Appendix~\ref{appA} for detailed computations. Using these functions $t^+_n$ (or $t^-_n$), one can construct a sequence of projections $\uppi^{(n)}(x) = (x_1t^+_n(x_1), 1-t^+_n(x_1))$ with corresponding densities $\rho_n^+(x)$ such that $\lim_{n \to \infty}\rho_n^+(x)=2$; see \cref{fig4c}.
	\begin{figure}[h]
	\centering
	
	\subfloat[Solutions of $(t+x_1t')^2+(t')^2=4$ with $t(0)=0.5$ and $t(0)=2$.\label{fig4a}]{%
		\includegraphics[width=0.45\textwidth]{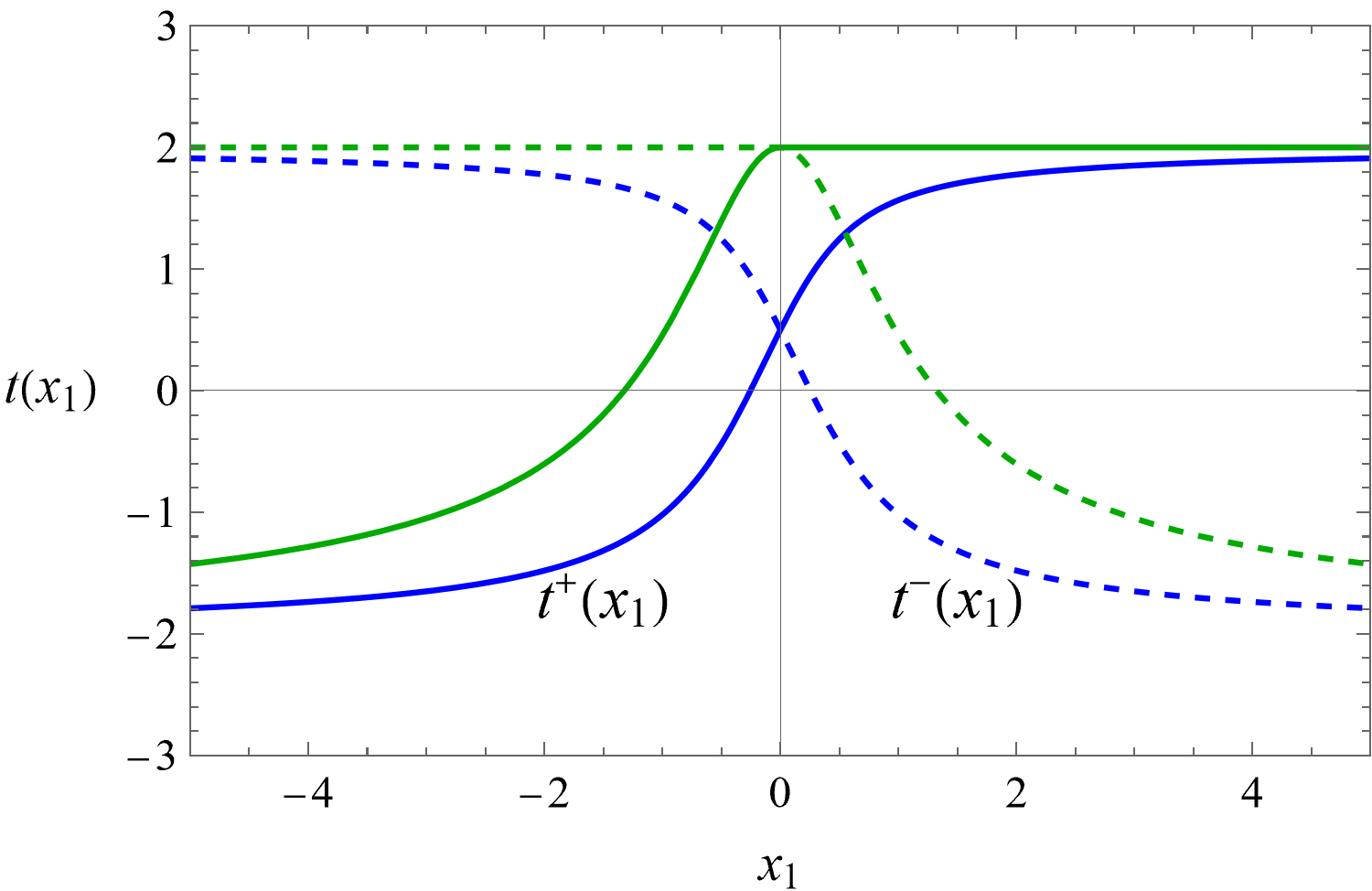}%
	}%
	\hfill 
	\subfloat[$\lim_{n \to \infty}t_n^+=t^+$, where $t^+(0)=0.5$.\label{fig4b}]{%
		\includegraphics[width=0.45\textwidth]{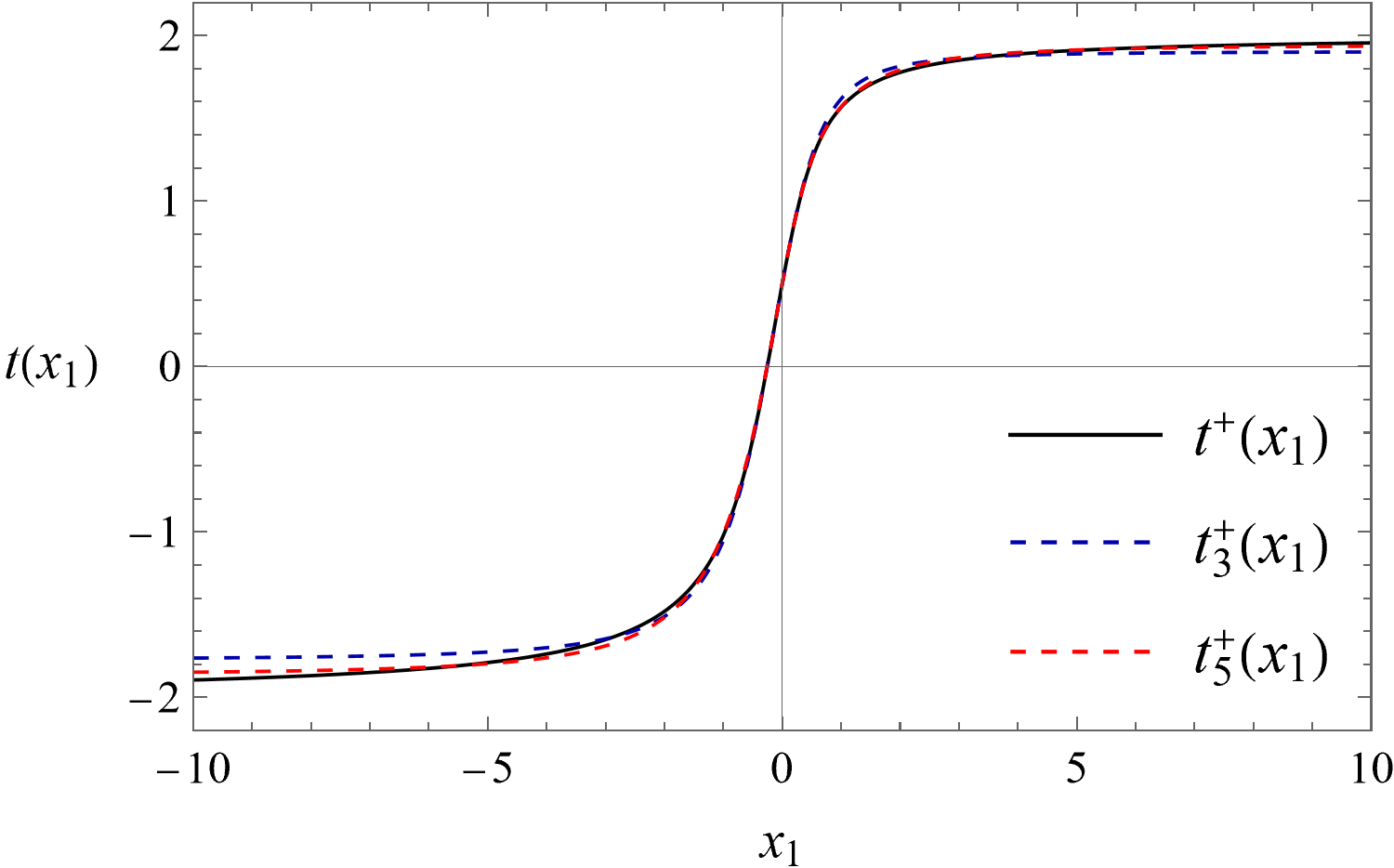}%
	}%
	
	\vspace{0.2cm} 
	
	\subfloat[$\lim_{n \to \infty }\rho_n^+(x)=2$ for $t^+(0)=0.5$.\label{fig4c}]{
		\includegraphics[width=0.45\textwidth]{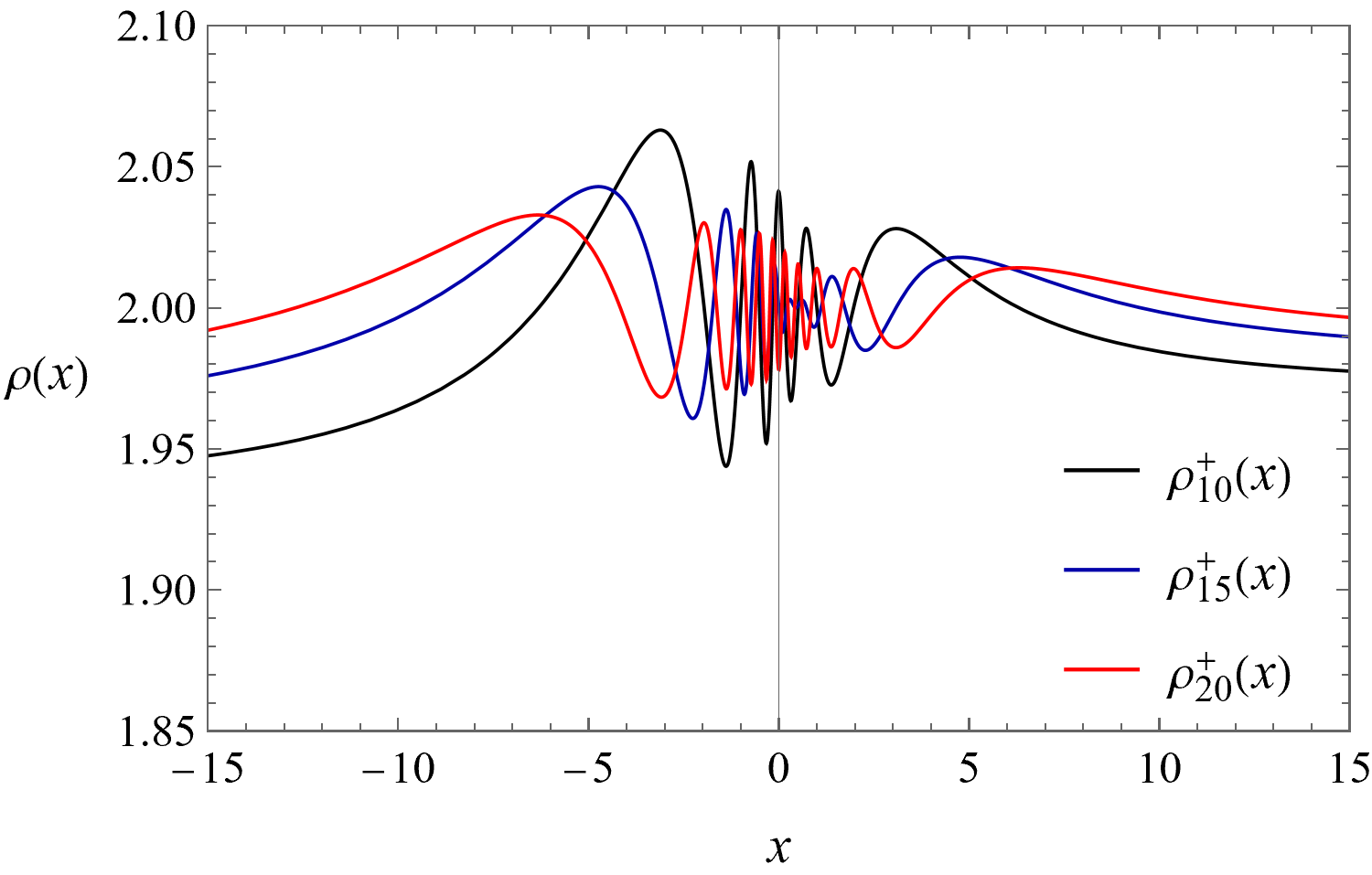}%
	}%
	\hfill
	\subfloat[A non-differentiable projection of density $\rho(x)=2$.\label{fig4d}]{%
		\includegraphics[width=0.45\textwidth]{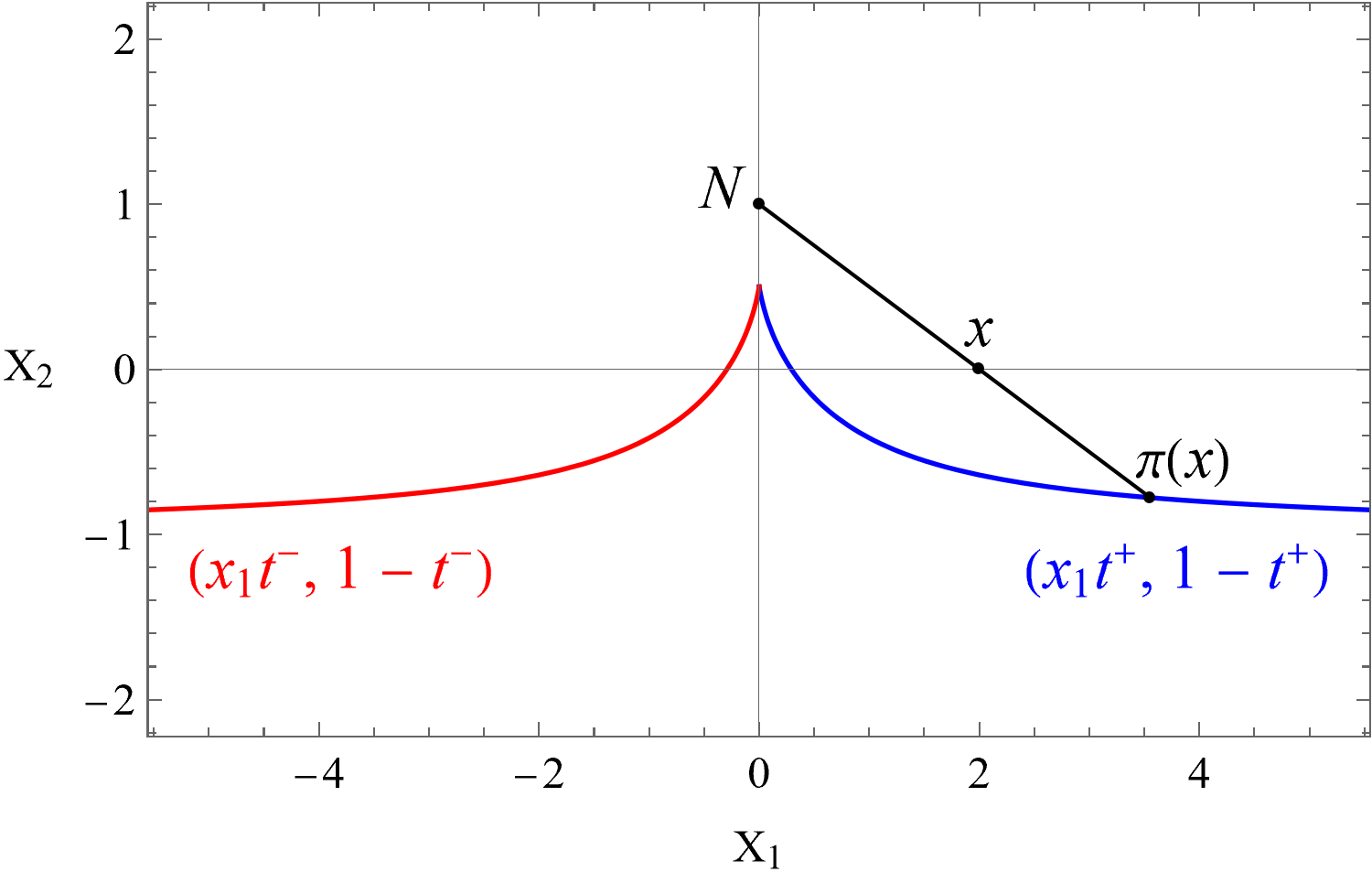}%
	}%
	
	\caption{Construction of a projection having density $\rho(x)=2$.}
	\label{fig4}
\end{figure}

\paragraph{A non-differentiable projection for $\rho(x)=2$}
By using the solution curves $t^+(x_1)$ and $t^-(x_1)$ satisfying the initial condition $t(0)=0.5$, we define the projection
\[
\uppi(x) = \begin{cases}
	\big(x_1t^+(x_1), \, 1-t^+(x_1)\big) & \text{if } x_1 \geq 0, \\
	\big(x_1t^-(x_1), \, 1-t^-(x_1)\big) & \text{if } x_1 \leq 0,
\end{cases}
\]
which is not differentiable at $x_1=0$ but possesses the density $\rho(x)=2$ for all $x_1 \in \mathbb{R}$; see \cref{fig4d}. Similarly, many such non-differentiable projections can be constructed.

\subsection{Stereographic projection on a circle}
Let $N=(0,\lambda)$ be the north pole, and consider the stereographic projection of a subset $D \subset \mathbb{R}^2$ on the circle $\mathbb{S} : X_1^2+(X_2-(\lambda-1))^2=1$. Using the expression in \eqref{eq2.3}, the density of the chordal distance at a point $x=(x_1,x_2) \in D$ is written as
\begin{subequations}\label{eq3.11}
	\begin{empheq}[left={\rho(x)=\empheqlbrace}]{alignat=2}
		&\lim_{y \to x}\frac{2|(y_2-\lambda)x_1-(x_2-\lambda)y_1|}{|x-N||y-N||x-y|}
		&&\quad \text{if } x \neq N, \label{eq3.11a} \\
		&\lim_{y \to N} \frac{2|y_2-\lambda|}{|y-N|^2} 
		&&\quad \text{if } x=N. \label{eq3.11b}
	\end{empheq}
\end{subequations}
\begin{lemma}\label{lemma3.2}
	Let $f: \mathbb{R} \to \mathbb{R}$ be a differentiable function, and let $D=\{(x_1,f(x_1)) : x_1 \in \mathbb{R}\}\subset \mathbb{R}^2$. For the stereographic projection of $D$ on the circle $\mathbb{S} : X_1^2+(X_2-(\lambda-1))^2=1$ with respect to the north pole $N=(0,\lambda)$, the density of the chordal distance exists at any point $x=(x_1,f(x_1))\neq N$ and equals
	\[
	\rho(x) = \begin{cases}
		\cfrac{2|x_1f'(x_1)+\lambda - f(x_1)|}{[x_1^2+(f(x_1)-\lambda)^2]\sqrt{1+f'(x_1)^2}} & \text{if } f'(x_1) \text{ is finite}, \\[4mm]
		\cfrac{2|x_1|}{x_1^2+(f(x_1)-\lambda)^2} & \text{otherwise}.
	\end{cases}
	\]
	Furthermore, if $N \in D$, the density exists at $x=N$ if and only if $f$ is twice differentiable at $x_1=0$ with $f'(0)=0$, in which case $\rho(N) = |f''(0)|$.
\end{lemma}
\begin{proof} Let $x=(x_1,x_2)=(x_1,f(x_1))$ and $y=(y_1,y_2)=(y_1,f(y_1))$ be points in $D$. We evaluate the density at $x$ by examining two cases: $x \neq N$ and $x = N$.
	
	\noindent\textbf{Case 1} ($x \neq N$). Evaluating the limit in \eqref{eq3.11a} at $(x_1,f(x_1))\neq (0,\lambda)$ yields
	\begin{align}
		\rho(x)&=\lim_{y_1\to x_1}\frac{2|x_1(f(y_1)-\lambda)-y_1(f(x_1)-\lambda)|}{|x-N||y-N|\sqrt{(x_1-y_1)^2+(f(x_1)-f(y_1))^2}}\nonumber\\
		&=\frac{2}{x_1^2+(f(x_1)-\lambda)^2}\times \lim_{y_1\to x_1} \frac{|x_1(f(y_1)-f(x_1))+(y_1-x_1)(\lambda-f(x_1))|}{\sqrt{(x_1-y_1)^2+(f(x_1)-f(y_1))^2}}\nonumber\\
		&=\frac{2}{x_1^2+(f(x_1)-\lambda)^2}\times\lim_{y_1\to x_1} \frac{\left|x_1\cfrac{f(y_1)-f(x_1)}{y_1-x_1}+\lambda-f(x_1)\right|}{\sqrt{1+\left(\cfrac{f(y_1)-f(x_1)}{y_1-x_1}\right)^2}}\nonumber \\
		&=\frac{2|x_1f'(x_1)+\lambda-f(x_1)|}{[x_1^2+(f(x_1)-\lambda)^2]\sqrt{1+f'(x_1)^2}}.\label{eq3.12}
	\end{align}
	If $f'(x_1)$ is unbounded, then \eqref{eq3.12} simplifies to
	\begin{equation}\label{eq3.13}
		\rho(x)=\frac{2|x_1|}{x_1^2+(f(x_1)-\lambda)^2}.
	\end{equation}
	
\noindent\textbf{Case 2} ($x = N$). Since $x=N$ implies $(x_1,f(x_1))=(0,\lambda)$, the limit in \eqref{eq3.11b} is a $0/0$ indeterminate form. Applying L'H\^opital's rule yields
\[
\rho(N)=\lim_{y \to N} \frac{2|y_2-\lambda|}{|y-N|^2}=\lim_{y_1 \to 0}\frac{2|f(y_1)-\lambda|}{y_1^2+(f(y_1)-\lambda)^2}=\left|\lim_{y_1 \to 0}\frac{f'(y_1)}{y_1+(f(y_1)-\lambda)f'(y_1)}\right|,
\]
which is finite if and only if $f'(0)=0$ and $f$ is twice differentiable at $x_1=0$.
Indeed, these conditions yield
\[
\rho(N) = \left| \lim_{y_1 \to 0} \frac{f'(y_1)/y_1}{1 + (f(y_1) - \lambda) (f'(y_1)/y_1)} \right| = \left| \frac{f''(0)}{1 + 0 \cdot f''(0)} \right| = |f''(0)|.
\]
This completes the proof. 	
\end{proof}
The next result establishes conditions under which the density exists at the intersection point of two curves.
\begin{proposition}\label{prop3.3}
	Let $D \subset \mathbb{R}$ and let $f, h : D \to \mathbb{R}$ be differentiable functions satisfying $f(x_0)=h(x_0)$ for some $x_0 \in D$. Denote $F=\{(x_1,f(x_1)): x_1 \in D\}$ and $H=\{(x_1,h(x_1)): x_1 \in D\} $. Consider the stereographic projection of $F \cup H$ on the circle $\mathbb{S}: X_1^2+(X_2-(\lambda-1))^2=1$ with respect to the north pole $N=(0,\lambda)$, and let $k = f(x_0)-\lambda$. If $(x_0, f(x_0)) \neq N$, the density exists at $(x_0, f(x_0))$ if and only if either of the following conditions holds:
	\begin{equation}\label{eq3.14}
	f'(x_0) = h'(x_0)
	\end{equation}
		or 
	\begin{equation}\label{eq3.15}
			\frac{f'(x_0)+h'(x_0)}{1-f'(x_0)h'(x_0)} = \frac{2kx_0}{x_0^2-k^2}.
	\end{equation} 	
If $N \in F \cup H$, the density exists at $N$ if and only if both $f$ and $h$ are twice differentiable at $x_0=0$ with $f'(0)=0=h'(0)$.
\end{proposition}

\begin{proof}
	 The density exists for $F \cup H$ at $(x_0, f(x_0))$ if and only if the densities for $F$ and $H$ each exist and are equal at that point. For $(x_0, f(x_0)) \neq N$, applying \cref{lemma3.2} to $F$ and $H$ and equating their densities yields
	 \[
	 \frac{2|x_0f'(x_0)+\lambda-f(x_0)|}{[x_0^2+(f(x_0)-\lambda)^2]\sqrt{1+f'(x_0)^2}} = \frac{2|x_0h'(x_0)+\lambda-h(x_0)|}{[x_0^2+(h(x_0)-\lambda)^2]\sqrt{1+h'(x_0)^2}}.
	 \]
	 Squaring both sides, substituting $f(x_0)=h(x_0)$, and setting $k = f(x_0)-\lambda = h(x_0)-\lambda$, we obtain
	 \begin{equation}\label{eq3.16}
	 	\big[f'(x_0)-h'(x_0)\big] \big[(x_0^2-k^2)\big(f'(x_0)+h'(x_0)\big) - 2kx_0\big(1-h'(x_0)f'(x_0)\big)\big] = 0.
	 \end{equation}
	 Setting each factor to zero leads to the conditions \eqref{eq3.14} and \eqref{eq3.15}.

Finally, if $N \in F \cup H$, the requirement that both $f$ and $h$ are twice differentiable at $x_0=0$ with $f'(0)=0=h'(0)$ for the existence of the density at $N$ follows immediately from \cref{lemma3.2}.
	\end{proof}
	
	\begin{remarks}
		
		\begin{itemize}			
			\item[(i)] If $f'(x_0)$ is finite but $h'(x_0)$ is unbounded, then condition \eqref{eq3.15} reduces to $f'(x_0)=-(x_0^2-k^2)/(2kx_0)$. Moreover, if both $f'(x_0)$ and $h'(x_0)$ are unbounded, density always exists at $(x_0,f(x_0))$.
			
				\item[(ii)] Note that condition \eqref{eq3.14} is independent of the point $(x_0,f(x_0))$, whereas condition \eqref{eq3.15} can be analyzed via three following cases:
				\begin{description}
					\item[Case 1] ($x_0=0, k \neq 0$). In this case, \eqref{eq3.15} takes the form $f'(x_0)=-h'(x_0)$.
					\item[Case 2] ($x_0\neq 0, k= 0$). Similarly, \eqref{eq3.15} yields $f'(x_0)=-h'(x_0)$.
					\item[Case 3] ($x_0\neq0, k \neq 0$). Two subcases arise here:
					\begin{itemize}
						\item[(a)] When $x_0^2 = k^2$, \eqref{eq3.15} reduces to $f'(x_0)h'(x_0)=1$.
						\item[(b)] If $x_0^2 \neq k^2$, then we have
						\begin{equation}\label{eq3.17}
							\tan(\theta_1+\theta_2) = \frac{2kx_0}{x_0^2-k^2} =  \tan\big(2\arctan(k/x_0)\big),
						\end{equation}
						where $f'(x_0)=\tan\theta_1$ and $h'(x_0)=\tan\theta_2$.
					\end{itemize}
				\end{description}
		\end{itemize}
		
	\end{remarks}

Next, in the following construction, we present a set consisting of three curves such that the density exists at their point of intersection. These curves are chosen such that the density takes the same value along each of the three curves; or equivalently, every pair of these curves satisfies the conditions given in \cref{prop3.3}.

\begin{figure}[H]
	\centering
	\includegraphics[width=0.45\textwidth]{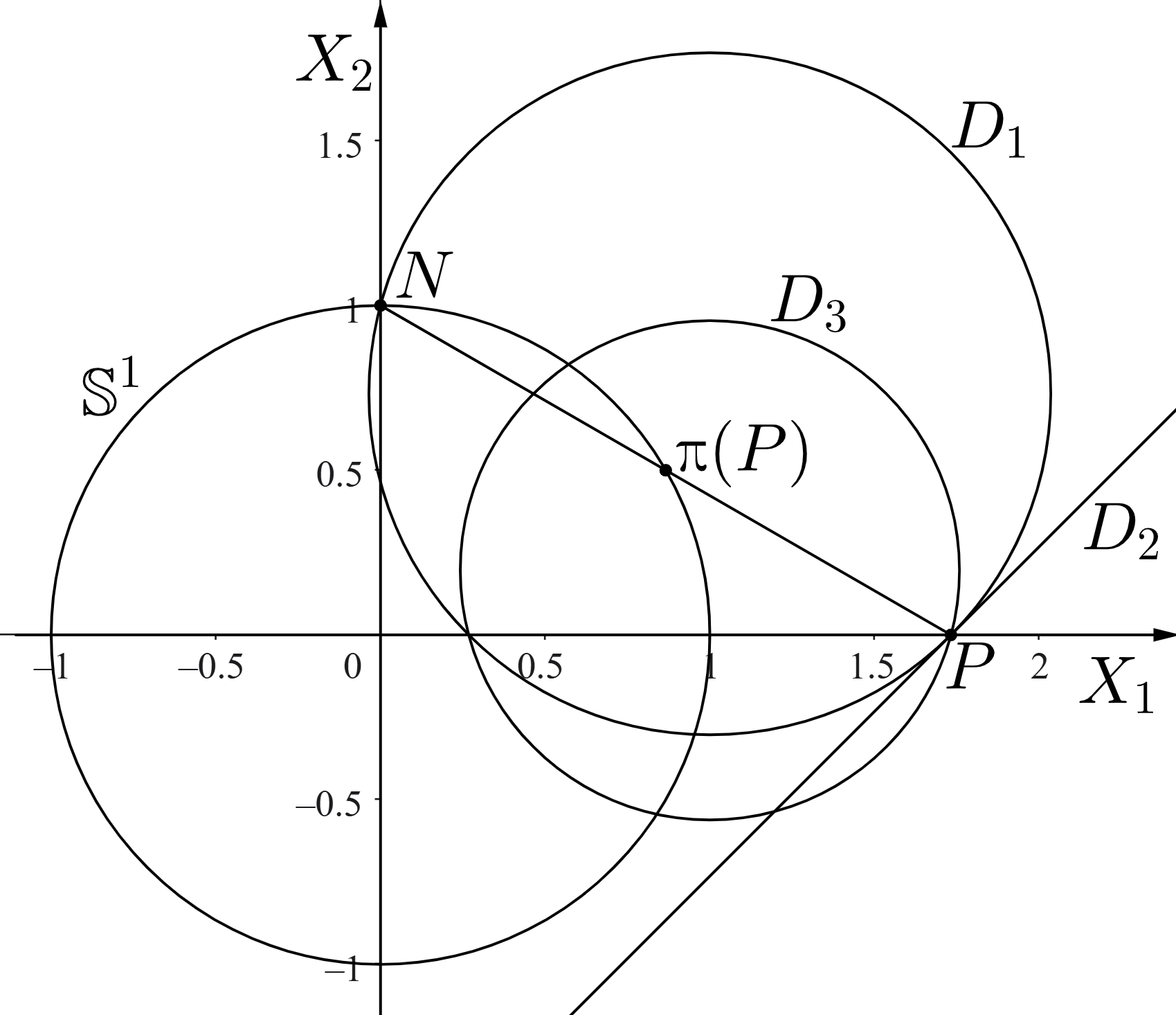}
	\caption{Density exists at $P=(\sqrt{3},0)$ for the projection of $D_1\cup D_2 \cup D_3$ on $\mathbb{S}^1$.}\label{fig5}
\end{figure}

\begin{construction}\label{construction3.3}
	Consider the circle $D_1 : (X_1-1)^2 + \big(X_2-(\sqrt{3}-1)\big)^2 = 2(\sqrt{3}-1)^2$ passing through the point $P=(\sqrt{3},0)$, and the line $D_2 : X_1 -X_2= \sqrt{3}$, which is tangent to $D_1$ at $P$ (see \cref{fig5}). By condition \eqref{eq3.14}, the density exists at $P$ for the projection of $D_1 \cup D_2$ on $\mathbb{S}^1$ with respect to the north pole $N=(0,1)$. Next, one can construct a circle $D_3 : (X_1-1)^2 + \big(X_2-(3\sqrt{3}-5)\big)^2 = 56 - 32\sqrt{3}$ such that condition \eqref{eq3.17} is satisfied. Choosing a circle for $D_3$ is not a restrictive requirement; any curve that exhibits the appropriate slope at $P$ suffices. Using \eqref{eq3.11}, the density for $D_1 \cup D_2 \cup D_3$ is evaluated as $\rho(P) = 1 /(\sqrt{6}-\sqrt{2})$. In fact, the density of $D_1$ and $D_3$ at $P$ can also be computed using \cref{circ proj}.
\end{construction}

\section{Existence of density in $\mathbb{R}^3$ } \label{section4}
In this section, we study the stereographic images of the plane $\mathbb{P}^2: X_3=0$. First, we characterize the conformal stereographic projections of $\mathbb{P}^2$, and subsequently prove that these conformal projections are the only differentiable projections for which the density exists. Furthermore, we construct a non-differentiable stereographic projection that still possesses a density. Finally, the existence of the density for the projection of $\mathbb{P}^2$ on an ellipsoid is explored.

\subsection{Characterization of conformal perspectivities}
Let $N=(0,0,\lambda)$ with $\lambda \neq 0$ denote the north pole, let $x=(x_1,x_2,0)$ represent a point on the plane $\mathbb{P}^2:X_3=0$, and let $t(x)$ be a real-valued differentiable function of $x_1$ and $x_2$. A differentiable stereographic image of $\mathbb{P}^2$ is written as 
\begin{align}
	\uppi(x) &= (0,0,\lambda) + t(x)\big[(x_1,x_2,0) - (0,0,\lambda)\big] \nonumber \\
	&= \big(x_1t(x), x_2t(x), \lambda-\lambda t(x)\big). \label{eq4.1}
\end{align}
Kasner and De Cicco \cite{KC46} proved that \emph{``there are no surfaces other than spheres and planes for which there exists a conformal perspectivity upon a plane from a given point."} 
\begin{theorem}[Kasner, De Cicco]
	If a surface admits a conformal perspectivity on a given sphere, then the surface is also a sphere (or plane).
\end{theorem}
We also arrive at the same result for the projection \eqref{eq4.1} by using the following standard definition of conformality for a map $f$ between two surfaces $\mathcal{S}_1$ and $\mathcal{S}_2$ \cite[p.~136]{Prebook}.
\begin{definition}\label{conformal}
	A local diffeomorphism $f: \mathcal{S}_1 \rightarrow \mathcal{S}_2$ is conformal if and only if, for any surface patch $\sigma$ of $\mathcal{S}_1$, the first fundamental forms of the patches $\sigma$ of $\mathcal{S}_1$ and $f \circ \sigma$ of $\mathcal{S}_2$ are proportional. 
\end{definition}
The coefficients $E, F$ and $G$ of the first fundamental form $E \, dx_1^2 + 2F \, dx_1 \, dx_2 + G \, dx_2^2$ for the mapping $\uppi$ defined in \eqref{eq4.1} are evaluated as
\begin{equation}\label{EFG}
	\left. \begin{aligned}
		E &= (t + x_1t_{x_1})^2 + (x_2 t_{x_1})^2 + \lambda^2(t_{x_1})^2, \\
		G &= (x_1 t_{x_2})^2 + (t + x_2t_{x_2})^2 + \lambda^2(t_{x_2})^2, \\
		F &= (x_1^2 + x_2^2 + \lambda^2)t_{x_1}t_{x_2} + (x_1t_{x_2} + x_2t_{x_1})t,
	\end{aligned} \right\}
\end{equation}
where $t_{x_1} = \partial t(x_1,x_2) / \partial x_1$ and $t_{x_2} = \partial t(x_1,x_2) / \partial x_2$. The conformality of $\uppi$ requires that $E=G$ and $F=0$. By employing these conditions, the conformal projections are derived in the following theorem.
\begin{theorem}\label{th4.2}
	For the north pole $N=(0,0,\lambda)$ with $\lambda \neq 0$, the conformal stereographic image of the plane $X_3=0$ is either a plane of the form $X_3=k$, or a sphere of the form $X_1^2+X_2^2+(X_3-k)^2=(\lambda-k)^2$, where $k$ is a constant such that $k \neq \lambda$.
\end{theorem}
\begin{proof} In the stereographic projection \eqref{eq4.1}, we assume that $t(x) \neq 0$ for all $x \in \mathbb{P}^2$; otherwise, the Jacobian matrix of $\uppi$ is no longer of rank 2 at any point $x$ where $t(x)=0$, destroying the conformality of $\uppi$ at that point.
	
We write the condition of conformality, $E=G$ and $F=0$, as
	\begin{equation}\label{eq4.3}
		(E-G)+i \, 2F=0,
	\end{equation}
	where $i$ is the imaginary unit. Substituting the expressions from \eqref{EFG} into \eqref{eq4.3} yields
	\[
	(t_{x_1} + i t_{x_2}) \big[ 2(x_1 + i x_2)t + (x_1^2 + x_2^2 + \lambda^2)(t_{x_1} + i t_{x_2}) \big] = 0.
	\]
	Now, $t_{x_1}+it_{x_2}=0$ implies $t_{x_1}=0$ and $t_{x_2}=0$, which gives the solution $t=k_1$, where $k_1$ is an arbitrary constant. From the other equation,
	\[
	2(x_1+ix_2)t+(x_1^2+x_2^2+\lambda^2)(t_{x_1}+it_{x_2})=0,
	\]
	separating real and imaginary parts leads to the system:
	\begin{align}
		(x_1^2+x_2^2+\lambda^2)t_{x_1}+2x_1t&=0, \label{eq4.4}\\
		(x_1^2+x_2^2+\lambda^2)t_{x_2}+2x_2t&=0. \label{eq4.5}
	\end{align} 
	Solving \eqref{eq4.4} via separation of variables yields $t = h(x_2) / (x_1^2 + x_2^2 + \lambda^2)$, which satisfies \eqref{eq4.5} if and only if $h(x_2)$ is a constant. Therefore, the general solution to the system \eqref{eq4.4}--\eqref{eq4.5} is given by $t = k_2 / (x_1^2 + x_2^2 + \lambda^2)$, where $k_2$ is an arbitrary constant.
	
	For the constant solution $t = k_1$ with $k_1 \neq 0$, the stereographic image is given by
	\begin{equation}\label{eq4.6}
		\uppi(x) = \big(k_1x_1, k_1x_2, \lambda(1-k_1)\big),
	\end{equation}
	which represents the plane $X_3 = \lambda(1-k_1)$. The other solution $t = k_2 / (x_1^2 + x_2^2 + \lambda^2)$ with $k_2 \neq 0$ yields the projection 
	\begin{equation}\label{eq4.7}
		\uppi(x) = \left( \frac{k_2x_1}{x_1^2+x_2^2+\lambda^2},  \frac{k_2x_2}{x_1^2+x_2^2+\lambda^2},  \lambda - \frac{k_2\lambda}{x_1^2+x_2^2+\lambda^2} \right),
	\end{equation}
	which represents a family of spheres of the form  
	\[
	X_1^2 + X_2^2 + \left( X_3 - \left( \lambda - \frac{k_2}{2\lambda} \right) \right)^2 = \left( \frac{k_2}{2\lambda} \right)^2.
	\]	
	Thus, the conformal stereographic images of $X_3=0$ are given by
	\[
	X_3 = k \quad \text{and} \quad X_1^2 + X_2^2 + (X_3-k)^2 = (\lambda-k)^2, \quad \text{where } k \neq \lambda.
	\]
	Note that $k = \lambda$ results in degenerate stereographic images.
\end{proof}

\subsection{Characterization of the density for differentiable projections}
The density of the chordal distance at a point $x=(x_1,x_2,0)$ for the stereographic projection $\uppi$ defined in \eqref{eq4.1} is given by
\begin{align}
	\rho(x)&=\lim_{y \to x}\frac{|\uppi(y)-\uppi(x)|}{|y-x|}\nonumber\\
	&= \lim_{y \to x} \frac{\sqrt{\big(y_1t(y)-x_1t(x)\big)^2 + \big(y_2t(y)-x_2t(x)\big)^2 + \lambda^2\big(t(y)-t(x)\big)^2}}{\sqrt{(y_1-x_1)^2 + (y_2-x_2)^2}}. \label{density}
\end{align}
For the sake of simplicity, we sometimes analyze the squared density
\begin{equation}\label{limit}
	\rho(x)^2=\lim_{(y_1,y_2) \to (x_1,x_2)} \frac{(y_1t(y)-x_1t(x))^2 + (y_2t(y)-x_2t(x))^2 + \lambda^2(t(y)-t(x))^2}{(y_1-x_1)^2 + (y_2-x_2)^2}.
\end{equation}
The following lemma establishes a necessary condition for the existence of this density.
\begin{lemma}\label{lemma4.3} 
	A necessary condition for the existence of the density at a point $x=(x_1,x_2,0)$ for the differentiable stereographic projection 
	\[
	\uppi(x) = \big(x_1t(x), x_2t(x), \lambda-\lambda t(x)\big), ~  \lambda \neq 0, ~ t(x) \neq 0,
	\]
	is given by the identity
	\[
	(x_1^2+x_2^2+\lambda^2)(t_{x_1})^2 + 2x_1tt_{x_1} = (x_1^2+x_2^2+\lambda^2)(t_{x_2})^2 + 2x_2tt_{x_2},
	\]
	which is equivalent to saying that the coefficients $E$ and $G$ of the first fundamental form of $\uppi$ must be equal.
\end{lemma}
\begin{proof}
	A necessary condition for the existence of the simultaneous limit \eqref{limit} is that the repeated limits exist and are equal. We evaluate the first repeated limit as follows:
	\begin{align}
		&\lim_{y_1\to x_1}\lim_{y_2\to x_2} \frac{(y_1t(y_1,y_2)-x_1t(x_1,x_2))^2+(y_2t(y_1,y_2)-x_2t(x_1,x_2))^2+\lambda^2(t(y_1,y_2)-t(x_1,x_2))^2}{(y_1-x_1)^2+(y_2-x_2)^2}\nonumber\\
		&=\lim_{y_1\to x_1} \frac{(y_1t(y_1,x_2)-x_1t(x_1,x_2))^2+(x_2t(y_1,x_2)-x_2t(x_1,x_2))^2+\lambda^2(t(y_1,x_2)-t(x_1,x_2))^2}{(y_1-x_1)^2}\nonumber\\
		&=\lim_{y_1\to x_1} \left[\begin{aligned} &\left(t(y_1,x_2) +x_1\frac{t(y_1,x_2)-t(x_1,x_2)}{y_1-x_1}\right)^2+\left(x_2\frac{t(y_1,x_2)-t(x_1,x_2)}{y_1-x_1}\right)^2\\   &\hspace{8cm}+\lambda^2\left(\frac{t(y_1,x_2)-t(x_1,x_2)}{y_1-x_1}\right)^2\end{aligned} \right]\nonumber\\
		&=(t(x_1,x_2)+x_1t_{x_1}(x_1,x_2))^2+(x_2 t_{x_1}(x_1,x_2))^2+\lambda^2(t_{x_1}(x_1,x_2))^2.\label{eq4.11}
	\end{align}
	Similarly, the second repeated limit yields
	\begin{align}
	&\lim_{y_2\to x_2} \lim_{y_1\to x_1}\frac{(y_1t(y_1,y_2)-x_1t(x_1,x_2))^2+(y_2t(y_1,y_2)-x_2t(x_1,x_2))^2+\lambda^2(t(y_1,y_2)-t(x_1,x_2))^2}{(y_1-x_1)^2+(y_2-x_2)^2}\nonumber\\
	&=(x_1 t_{x_2}(x_1,x_2))^2+(t(x_1,x_2)+x_2t_{x_2}(x_1,x_2))^2+\lambda^2(t_{x_2}(x_1,x_2))^2.\label{eq4.10}
\end{align}
	Equating \eqref{eq4.11} and \eqref{eq4.10} gives the desired condition
	\[
	(x_1^2+x_2^2+\lambda^2)(t_{x_1})^2+2x_1t t_{x_1}= (x_1^2+x_2^2+\lambda^2)(t_{x_2})^2+2x_2tt_{x_2}.
	\]
	Note that the expressions in \eqref{eq4.11} and \eqref{eq4.10} are exactly the coefficients $E$ and $G$ of the first fundamental form of $\uppi$, respectively.
\end{proof}
\begin{theorem}\label{theorem4.4}
	For a differentiable stereographic projection of the plane $X_3=0$ with respect to the north pole $N=(0,0,\lambda)$ with $\lambda \neq 0$, the density of the chordal distance exists if and only if the projection is conformal. Moreover, the only possible densities are given by $\rho(x)=|\lambda-k|/|\lambda|$ and $\rho(x)=2|\lambda||\lambda-k| / (x_1^2+x_2^2+\lambda^2)$ with $k \neq \lambda$.
\end{theorem}
\begin{proof}
First, we prove that $\uppi$ is conformal assuming that the density exists. Under this assumption, the simultaneous limit \eqref{limit} evaluated along the straight line $X_1-x_1 = X_2-x_2$ must be equal to the repeated limits in \eqref{eq4.11} and \eqref{eq4.10}. Letting $x=(x_1,x_2,0)$ be fixed, with $y_1=x_1+h$ and $y_2=x_2+h$, we define $s(h) := t(y_1,y_2) = t(x_1+h,x_2+h)$.
Note that $s(0)=t(x_1,x_2)$, $s'(h) = t_{y_1}(y_1,y_2) + t_{y_2}(y_1,y_2)$ and $s'(0) = t_{x_1}(x_1,x_2) + t_{x_2}(x_1,x_2)$. Evaluating the limit in \eqref{limit} along this straight line yields
\begin{align*}
	& \lim_{h \to 0} \frac{\big((x_1+h)s(h)-x_1s(0)\big)^2 + \big((x_2+h)s(h)-x_2s(0)\big)^2 + \lambda^2\big(s(h)-s(0)\big)^2}{2h^2} \\
	&= \frac{1}{2}\big[(x_1s'(0)+s(0))^2 + (x_2s'(0)+s(0))^2 + \lambda^2 s'(0)^2\big] \\
	&= \frac{1}{2} \left[ \begin{aligned}
		&\big(x_1[t_{x_1}(x_1,x_2)+t_{x_2}(x_1,x_2)] + t(x_1,x_2)\big)^2 + \big(x_2[t_{x_1}(x_1,x_2)+t_{x_2}(x_1,x_2)] + t(x_1,x_2)\big)^2 \\
		&\quad + \lambda^2[t_{x_1}(x_1,x_2) + t_{x_2}(x_1,x_2)]^2
	\end{aligned} \right].
\end{align*}
Equating this limit value with either \eqref{eq4.11} or \eqref{eq4.10} and applying the necessary condition from \cref{lemma4.3} establishes the identity
\[
(x_1^2+x_2^2+\lambda^2)t_{x_1}(x_1,x_2)t_{x_2}(x_1,x_2) + t(x_1,x_2)\big[x_1t_{x_2}(x_1,x_2) + x_2t_{x_1}(x_1,x_2)\big] = 0,
\]
which corresponds exactly to $F=0$. Combining $E=G$ and $F=0$ proves that $\uppi$ is conformal.

Conversely, assuming conformality, the explicit projections in \eqref{eq4.6} and \eqref{eq4.7} are written as
\begin{equation}\label{eq4.12}
	\uppi^p(x) := \left(\frac{\lambda-k_1}{\lambda}x_1, \frac{\lambda-k_1}{\lambda}x_2, k_1\right) \quad \text{with } k_1 \neq \lambda,
\end{equation} 
and
\begin{equation}\label{eq4.13}
	\uppi^s(x) := \left( \frac{2\lambda(\lambda-k_2)x_1}{x_1^2+x_2^2+\lambda^2}, \frac{2\lambda(\lambda-k_2)x_2}{x_1^2+x_2^2+\lambda^2}, \lambda - \frac{2\lambda^2(\lambda-k_2)}{x_1^2+x_2^2+\lambda^2} \right) \quad \text{with } k_2 \neq \lambda.
\end{equation}
Directly using the limit in \eqref{density}, the densities for the maps \eqref{eq4.12} and \eqref{eq4.13} can be evaluated as $\rho_p(x) = |\lambda-k_1|/|\lambda|$ and $\rho_s(x) = 2|\lambda||\lambda-k_2| / (x_1^2+x_2^2+\lambda^2)$, respectively. Denoting both $k_1$ and $k_2$ by a single parameter $k$, we obtain the possible densities $\rho(x)=|\lambda-k|/|\lambda|$ and $\rho(x)=2|\lambda||\lambda-k| / (x_1^2+x_2^2+\lambda^2)$ with $k \neq \lambda$. This completes the proof.
\end{proof}

\subsection{Construction of non-differentiable projections}	
By properly gluing parts of the conformal stereographic images of the plane $\mathbb{P}^2: X_3=0$, one can construct a non-differentiable projection whose density exists everywhere. 

Let the north pole be fixed at $N=(0,0,1)$. Then the conformal images of $\mathbb{P}^2$ in \eqref{eq4.12} and \eqref{eq4.13} reduce to
\begin{equation}\label{eq4.14}
	\uppi^p(x)=\big((1-k_1)x_1, (1-k_1)x_2, k_1\big), \quad k_1 \neq 1,
\end{equation}
and
\begin{equation}\label{eq4.15}
	\uppi^s(x)=\left(\frac{2(1-k_2)x_1}{1+x_1^2+x_2^2},\frac{2(1-k_2)x_2}{1+x_1^2+x_2^2},1-\frac{2(1-k_2)}{1+x_1^2+x_2^2}\right), \quad k_2 \neq 1,
\end{equation}
with the corresponding densities given by $\rho^{}_p(x)=|1-k_1|$ and $\rho^{}_s(x)=2|1-k_2|/(1+x_1^2+x_2^2)$, respectively. For the set
\[
D=\left\{x \in \mathbb{P}^2:|x|=\sqrt{\cfrac{1+k_1-2k_2}{1-k_1}}, k_1 \neq 1, k_2 \neq 1, |1-k_2| \geq |k_1-k_2|\right\}, 
\] one can readily verify that
\[
\left.\uppi^p(x)\right|_{x \in D}=\uppi^p(\mathbb{P}^2)\cap \uppi^s(\mathbb{P}^2)
\]
and $\rho^{}_p(x)=\rho^{}_s(x)$ holds for all $x\in D$. Using this fact, in the following construction, we define a projection whose density exists even at the points of non-differentiability.

\begin{construction}\label{construction4.1}
	Let $x=(x_1,x_2,0) \in \mathbb{P}^2$, and let $k_1 \neq 1$, $k_2 \neq 1$ with $|1-k_2|>|k_1-k_2|$. Then the density exists everywhere for the mapping
	\[
	\uppi(x)=\begin{cases}
		\left(\cfrac{2(1-k_2)x_1}{1+x_1^2+x_2^2},\cfrac{2(1-k_2)x_2}{1+x_1^2+x_2^2},1-\cfrac{2(1-k_2)}{1+x_1^2+x_2^2}\right) &\text{if } |x|\leq \sqrt{\cfrac{1+k_1-2k_2}{1-k_1}},\\
		\big((1-k_1)x_1, (1-k_1)x_2, k_1\big) &\text{if } |x|\geq \sqrt{\cfrac{1+k_1-2k_2}{1-k_1}},
	\end{cases} 
	\]
	which is not differentiable on $|x|=\sqrt{(1+k_1-2k_2)/(1-k_1)}$. We adopt the transformation $x_1=r \cos\theta$, $x_2=r \sin\theta$, to explicitly show the non-differentiability on $r=r_0=\sqrt{(1+k_1-2k_2)/(1-k_1)}$. For a fixed angle $\theta$, evaluating the left and right derivatives of $\uppi$ at $r=r_0$ yields
	\begin{align*}
		\lim_{r \to r_0^+}\frac{\partial \uppi}{\partial r}&=\left. \frac{\partial}{\partial r}\big((1-k_1)r \cos \theta, (1-k_1) r \sin \theta, k_1\big) \right|_{r=r_0}\\
		&=\big((1-k_1)\cos \theta, (1-k_1) \sin \theta, 0 \big),
	\end{align*}
	and
	\begin{align*}
		\lim_{r \to r_0^-}\frac{\partial \uppi}{\partial r}&=\left. \frac{\partial}{\partial r}\left(\frac{2(1-k_2)r \cos \theta}{1+r^2},\frac{2(1-k_2)r \sin \theta}{1+r^2},1-\frac{2(1-k_2)}{1+r^2}\right) \right|_{r=r_0}\\
		&=\left(\frac{(k_2-k_1)(1-k_1) \cos \theta}{1-k_2},\frac{(k_2-k_1)(1-k_1) \sin \theta}{1-k_2},\frac{\sqrt{(1+k_1-2k_2)(1-k_1)^3}}{1-k_2}\right).
	\end{align*}
	These left and right derivatives are not equal unless $1+k_1=2k_2$, whereas our assumption requires that $|1-k_2|>|k_1-k_2|$. Hence, $\uppi$ is not differentiable on $r=r_0$.
\end{construction} 

\subsection{Projection on an ellipsoid}
\begin{figure}[H]
	\centering
	\includegraphics[width=0.7\linewidth]{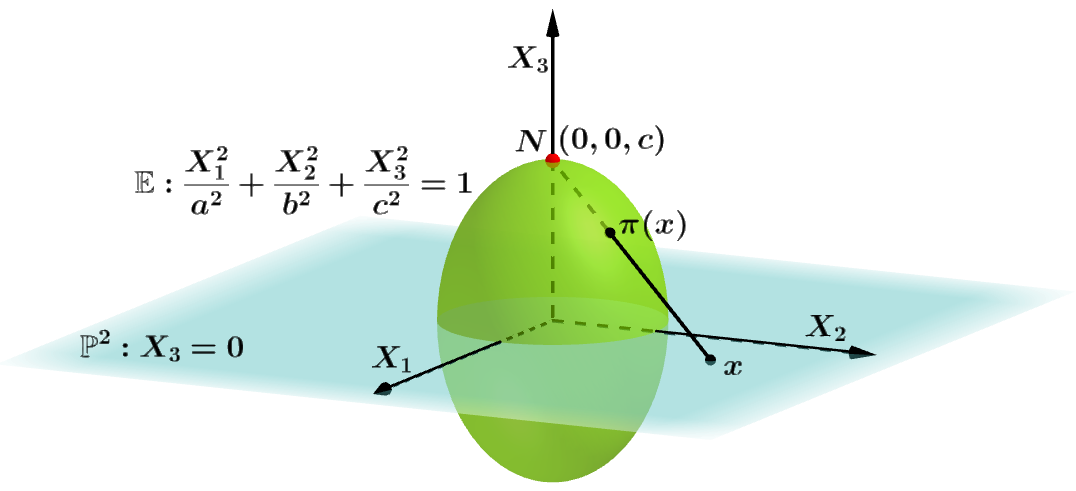}
	\caption{Projection of $\mathbb{P}^2$ on $\mathbb{E}$.}
	\label{fig6}
\end{figure}

Let $N=(0,0,c)$ denote the north pole on the ellipsoid $\mathbb{E} : X_1^2/a^2 + X_2^2/b^2 + X_3^2/c^2 = 1$, and let $x=(x_1,x_2,0)$ represent a point on the plane $\mathbb{P}^2: X_3=0$; see \cref{fig6}. The stereographic projection of $\mathbb{P}^2$ on $\mathbb{E}$ is given by
\begin{align}
	\uppi(x) &= (0,0,c) + \frac{2}{(x_1/a)^2 + (x_2/b)^2 + 1} \big[(x_1,x_2,0) - (0,0,c)\big] \label{ellprojection}\\
	&= \left( \frac{2x_1}{(x_1/a)^2+(x_2/b)^2+1}, \, \frac{2x_2}{(x_1/a)^2+(x_2/b)^2+1}, \, c\,\frac{(x_1/a)^2+(x_2/b)^2-1}{(x_1/a)^2+(x_2/b)^2+1} \right).\nonumber
\end{align}
The chordal distance on $\mathbb{P}^2$ induced by $\uppi$ is evaluated as
\[
\begin{aligned}
	g(x,y)
	&=|\uppi(x)-\uppi(y)|\\
	&=\frac{2\left[\sum\limits_{i=1}^{2} \left[x_i\left(\cfrac{y_1^2}{a^2}+\cfrac{y_2^2}{b^2}+1\right)-y_i\left(\cfrac{x_1^2}{a^2}+\cfrac{x_2^2}{b^2}+1\right)\right]^2+c^2\left(\cfrac{x_1^2-y_1^2}{a^2}+\cfrac{x_2^2-y_2^2}{b^2} \right)^2\right]^{1/2}}{\left( \cfrac{x_1^2}{a^2}+\cfrac{x_2^2}{b^2}+1 \right) \left(\cfrac{y_1^2}{a^2}+\cfrac{y_2^2}{b^2}+1\right)}.
\end{aligned}
\]
\begin{proposition}
	For the stereographic projection of the plane $\mathbb{P}^2: X_3=0$ on the ellipsoid $\mathbb{E} : X_1^2/a^2 + X_2^2/b^2 + X_3^2/c^2 = 1$ with respect to the north pole $N=(0,0,c)$, the density of the chordal distance exists if and only if $a=b=c$, in which case the density equals $\rho(x) = 2c^2/(x_1^2+x_2^2+c^2)$.
\end{proposition}
\begin{proof}
	Applying \cref{lemma4.3} to the projection \eqref{ellprojection} with $t(x)=2/[(x_1/a)^2+(x_2/b)^2+1]$, the necessary condition for the existence of the density is derived as
	\begin{equation}\label{eq4.17}
		\frac{x_1^2(x_1^2+x_2^2+c^2)}{a^4\left[(x_1/a)^2+(x_2/b)^2+1\right]}-\frac{x_1^2}{a^2}=\frac{x_2^2(x_1^2+x_2^2+c^2)}{b^4\left[(x_1/a)^2+(x_2/b)^2+1\right]}-\frac{x_2^2}{b^2}.
	\end{equation}
	Because the density exists for all $x=(x_1,x_2,0) \in \mathbb{P}^2$, evaluating \eqref{eq4.17} at the points $(1,0,0)$ and $(0,1,0)$ yields $a=c$ and $b=c$, respectively.
	
	Conversely, when $a=b=c$, the projection \eqref{ellprojection} reduces to the standard stereographic projection of $\mathbb{P}^2$ on a sphere of radius $c$. A direct calculation yields the density
	\[
	\rho(x)=\frac{2c^2}{x_1^2+x_2^2+c^2},
	\]
	which completes the proof.
\end{proof}
\section{Density for the projection of a circle and a sphere}\label{section5}
\begin{figure}[h]
	\centering
	\includegraphics[width=0.6\linewidth]{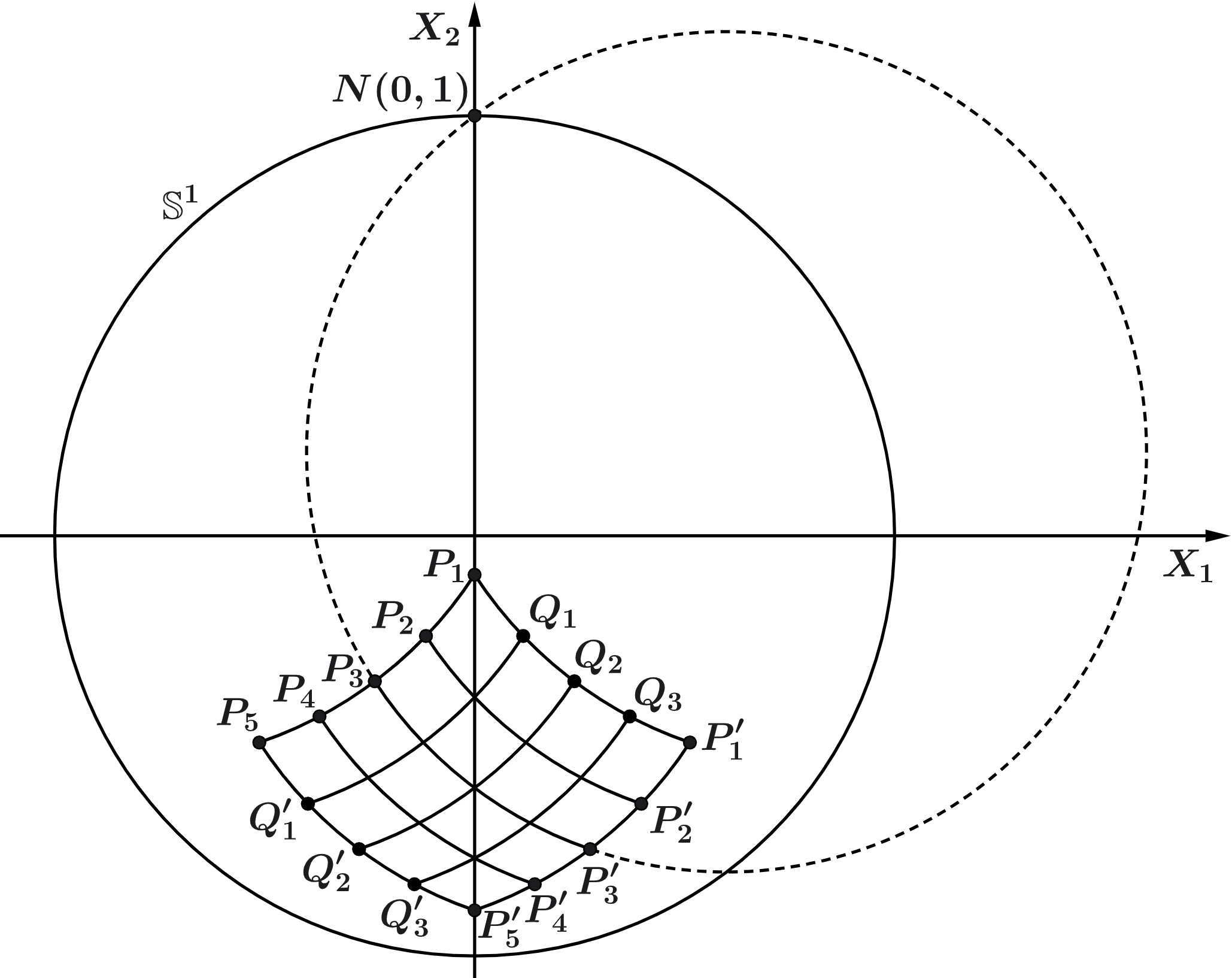}
	\caption{Projection of the mesh on $\mathbb{S}^1$ has the constant density $\rho(x)=1$.}
	\label{figure7}
\end{figure}

In this section, we present two straightforward computations of the densities for the stereographic projection of a circle on a unit circle and the projection of a sphere on a unit sphere. Furthermore, we construct a set with a mesh-like structure whose projection has constant density.
\begin{proposition}[Density for circle projection]\label{circ proj}
	For the stereographic projection of the circle $D : (X_1-a)^2+(X_2-b)^2=k^2, \, k>0$ on $\mathbb{S} : X_1^2+(X_2-(\lambda-1))^2=1$ with respect to the north pole $N=(0,\lambda)$, the density at $x=(x_1,x_2)$ is given by
	\[
	\rho(x)=\frac{1}{k}\left|1-\frac{a^2+(b-\lambda)^2-k^2}{x_1^2+(x_2-\lambda)^2} \right|.
	\]
	If $N \in D$, then the density exists at $x=N$ if and only if $a=0$ and $|b-\lambda|=k$, in which case $\rho(N)=1/k$.
\end{proposition}
\begin{proof}
We begin by computing the density at a point $x\neq N$ on the circle 
\begin{equation}\label{eq5.1}
	D: (X_1-a)^2+(X_2-b)^2=k^2, \quad k>0.
\end{equation}
The coordinate transformation
\begin{align*}
	X_1&=a+r \cos \theta,\\
	X_2&=b+r \sin \theta,
\end{align*}
where $r\geq 0$ and $0\leq \theta <2\pi$, converts \eqref{eq5.1} to $r=k$. Let $x=(x_1,x_2)=(a+k\cos\theta_1, b+k \sin \theta_1)$ and $y=(y_1,y_2)=(a+k \cos \theta_2, b+k \sin \theta_2)$ be any two distinct points on $D$. Then, the limit in \eqref{eq3.11a} is evaluated as
\begin{align*}
	&\lim_{y \to x}\frac{2|(y_2-\lambda)x_1-(x_2-\lambda)y_1|}{|x-N||y-N||x-y|}\\
	&=\frac{2}{x_1^2+(x_2-\lambda)^2}\lim_{\theta_2 \to \theta_1}\frac{|((b+k \sin \theta_2)-\lambda)(a+k \cos \theta_1)-((b+k \sin\theta_1)-\lambda)(a+k \cos\theta_2)|}{k[(\cos\theta_1-\cos\theta_2)^2+(\sin\theta_1-\sin \theta_2)^2]^{1/2}}\\
	&=\frac{2}{x_1^2+(x_2-\lambda)^2}\lim_{\theta_2 \to \theta_1}\frac{|a(\sin\theta_1-\sin\theta_2)+(\lambda-b)(\cos\theta_1-\cos\theta_2)+k\sin(\theta_1-\theta_2)|}{2|\sin\big((\theta_1-\theta_2)/2\big)|}.	
\end{align*}
Applying L'H\^{o}pital's rule yields the value of the limit as
\[
\frac{2|a\cos\theta_1+(b-\lambda)\sin\theta_1+k|}{x_1^2+(x_2-\lambda)^2},
\]
which can be rewritten in Cartesian form as
\[
\frac{2}{x_1^2+(x_2-\lambda)^2}\left|a\frac{x_1-a}{k}+(b-\lambda)\frac{x_2-b}{k}+k\right|
\]
or equivalently,
\begin{equation}\label{eq5.2}
	\frac{2|ax_1+(b-\lambda)x_2-a^2-b^2+k^2+b\lambda|}{k\big(x_1^2+(x_2-\lambda)^2\big)}.
\end{equation}
We rewrite the equation of the circle $(x_1-a)^2+(x_2-b)^2=k^2$ as 
\[
x_1^2+(x_2-\lambda)^2-2ax_1-2(b-\lambda)x_2+a^2+b^2-k^2-\lambda^2=0,
\]
which yields
\begin{equation}\label{eq5.3}
	ax_1+(b-\lambda)x_2=\frac{1}{2}\left[x_1^2+(x_2-\lambda)^2+a^2+b^2-k^2-\lambda^2\right].
\end{equation}
Substituting \eqref{eq5.3} into \eqref{eq5.2}, we obtain the density 
\[
	\rho(x)=\frac{1}{k}\left|1-\frac{a^2+(b-\lambda)^2-k^2}{x_1^2+(x_2-\lambda)^2} \right|.
\]
Note that when $a^2+(b-\lambda)^2=k^2$ (i.e., when the circle \eqref{eq5.1} passes through the north pole $N$), the density simplifies to $\rho(x)=1/k$ for all $x\neq N$. At the north pole $x=N=(0, \lambda)=(a+k \cos\theta_1, b+k \sin \theta_1)$, we compute the density via the limit in \eqref{eq3.11b} as follows:
\begin{align}
	&\lim_{\theta_2 \to \theta_1}\frac{2|b+k \sin \theta_2 - \lambda|}{(a+k \cos \theta_2)^2+(b+k \sin \theta_2- \lambda)^2}\label{eq5.4-1}\\
	&=2\left|\lim_{\theta_2 \to \theta_1}\frac{b+k \sin \theta_2 - \lambda}{(a+k \cos \theta_2)^2+(b+k \sin \theta_2- \lambda)^2}\right| \nonumber\\
	&=\left|\frac{\cos \theta_1}{-a \sin\theta_1 + (b- \lambda)\cos\theta_1}\right|, \label{eq5.4}
\end{align}
where the evaluation in \eqref{eq5.4} is obtained by applying L'H\^{o}pital's rule. Substituting $\cos\theta_1 = -a/k$ and $\sin\theta_1 = (\lambda-b)/k$ into \eqref{eq5.4} makes the denominator vanish, causing the value to be unbounded for $a \neq 0$. Hence, setting $a=0$ (which implies $(b-\lambda)^2=k^2$) and evaluating \eqref{eq5.4-1} yields $\rho(N)=1/k$, which completes the proof.
\end{proof}
Using \cref{circ proj}, the following construction presents a set (a mesh-like structure) whose projection on $\mathbb{S}^1$ has constant density. 
\begin{construction}
	In $\mathbb{R}^2$, consider the circle $\mathbb{S}^1$ with north pole $N=(0,1)$, and a unit circle $S$ passing through $N$. By \cref{circ proj}, the stereographic projection of $S$ on $\mathbb{S}^1$ has density $\rho(x)=1$ for $x \in S \setminus \{N\}$. As illustrated in \cref{figure7}, we choose the arcs $\wideparen{P_iP'_i}$, $i=1,\dots,5$, and $\wideparen{Q_jQ'_j}$, $j=1,\dots,3$, each taken from a unit circle passing through $N$. Together, these arcs form a mesh-like structure
	\[
	\mathcal{M}=\bigcup_{i=1}^{5} \wideparen{P_iP'_i}\ \cup\ \bigcup_{j=1}^{3} \wideparen{Q_jQ'_j}.
	\]
	Since the projection of each arc $\wideparen{P_iP'_i}$, $i=1,\dots,5$, and $\wideparen{Q_jQ'_j}$, $j=1,\dots,3$, has density $\rho(x)=1$, the density at the intersection points is also $\rho(x)=1$. Consequently, the projection of $\mathcal{M}$ on $\mathbb{S}^1$ has density $\rho(x)=1$ for all $x \in \mathcal{M}$.
\end{construction}
\begin{theorem}[Density for sphere projection]\label{thm2.3}
	For the stereographic projection of a sphere $S$ on the Riemann sphere $\mathbb{S}: X_1^2+X_2^2+(X_3-(\lambda-1))^2=1$ with respect to the north pole $N=(0,0,\lambda)$, the density of the chordal distance exists if and only if $S$ passes through $N$ and its center lies on the $X_3$-axis. Moreover, the density is constant and equal to the reciprocal of the radius of $S$.
\end{theorem}
\begin{proof} Consider a sphere defined by
	\begin{equation}\label{eq5.5}
		S: (X_1-a)^2+(X_2-b)^2+(X_3-c)^2=k^2, ~ k>0,
	\end{equation}
	and let $x=(x_1,x_2,x_3)$ and $y=(y_1,y_2,y_3)$ be two distinct points on it. Using \eqref{eq2.3a}, the density at $x \neq N$ can be written as
	\begin{align}
		\rho(x)&=\lim_{y\rightarrow x}\frac{2\left[\sum_{i=1}^{2}[x_i(y_3-\lambda)-y_i(x_3-\lambda)]^2\right]^{1/2}}{\left[x_1^2+x_2^2+(x_3-\lambda)^2\right]^{1/2}\left[y_1^2+y_2^2+(y_3-\lambda)^2\right]^{1/2}\left[\sum_{i=1}^{3}(x_i-y_i)^2\right]^{1/2}}\nonumber\\
		&=\frac{2}{x_1^2+x_2^2+(x_3-\lambda)^2}\lim_{y\rightarrow x}\frac{\left[\sum_{i=1}^{2}[x_i(y_3-\lambda)-y_i(x_3-\lambda)]^2\right]^{1/2}}{\left[\sum_{i=1}^{3}(x_i-y_i)^2\right]^{1/2}}.\label{eq5.6}
	\end{align}
	We employ the spherical coordinate transformation
	\begin{align*}
		X_1 &= a+r\sin\theta \cos\phi, \\
		X_2 &= b+r \sin\theta \sin\phi, \\
		X_3 &= c+r \cos\theta,
	\end{align*}
	where $r\geq0$, $0\leq \theta \leq \pi$ and $0\leq \phi < 2\pi$. This transformation reduces the sphere equation \eqref{eq5.5} to $r=k$. Accordingly, the points $x$ and $y$ on $S$ are written as $x=(x_1,x_2,x_3)=(a+k\sin\theta_1 \cos\phi_1,b+k \sin\theta_1 \sin\phi_1,c+k \cos\theta_1)$ and $y=(y_1,y_2,y_3)=(a+k\sin\theta_2 \cos\phi_2,b+k \sin\theta_2 \sin\phi_2,c+k \cos\theta_2)$. The limit in \eqref{eq5.6} then becomes
	\begin{equation}\label{eq5.7}
		\lim_{(\theta_2,\phi_2)\rightarrow(\theta_1,\phi_1)}\frac{\left[\begin{aligned}
				\left[ \begin{aligned}
					a(\cos\theta_2-\cos\theta_1) + (c-\lambda)(\sin\theta_1\cos\phi_1-\sin\theta_2\cos\phi_2) \\
					+ k(\sin\theta_1\cos\phi_1\cos\theta_2-\sin\theta_2\cos\phi_2\cos\theta_1)
				\end{aligned} \right]^2 \\
				+ \left[ \begin{aligned}
					b(\cos\theta_2-\cos\theta_1) + (c-\lambda)(\sin\theta_1\sin\phi_1-\sin\theta_2\sin\phi_2) \\
					+ k(\sin\theta_1\sin\phi_1\cos\theta_2-\sin\theta_2\sin\phi_2\cos\theta_1)
				\end{aligned} \right]^2
			\end{aligned}\right]^{1/2}}{\left[2\big(1-\sin\theta_1\sin\theta_2\cos(\phi_1-\phi_2)-\cos\theta_1\cos\theta_2\big)\right]^{1/2}}.
	\end{equation}
	Recall that a necessary condition for the existence of a simultaneous limit is that the corresponding repeated limits exist and are equal. We therefore evaluate the first repeated limit as follows:	
	\begin{align}
		&\lim_{\phi_2\rightarrow\phi_1}\lim_{\theta_2\rightarrow\theta_1}\frac{\left[\begin{aligned}
				\left[\begin{aligned}
					a(\cos\theta_2-\cos\theta_1) + (c-\lambda)(\sin\theta_1\cos\phi_1-\sin\theta_2\cos\phi_2) \\
					+ k(\sin\theta_1\cos\phi_1\cos\theta_2-\sin\theta_2\cos\phi_2\cos\theta_1)
				\end{aligned}\right]^2 \\
				+ \left[\begin{aligned}
					b(\cos\theta_2-\cos\theta_1) + (c-\lambda)(\sin\theta_1\sin\phi_1-\sin\theta_2\sin\phi_2) \\
					+ k(\sin\theta_1\sin\phi_1\cos\theta_2-\sin\theta_2\sin\phi_2\cos\theta_1)
				\end{aligned}\right]^2
			\end{aligned}\right]^{1/2}}{\left[2\big(1-\sin\theta_1\sin\theta_2\cos(\phi_1-\phi_2)-\cos\theta_1\cos\theta_2\big)\right]^{1/2}} \label{eq5.8}\\
		&\quad = \lim_{\phi_2\rightarrow\phi_1}\left[\frac{\big[(c-\lambda)\sin\theta_1+k\sin\theta_1\cos\theta_1\big]^2\big[2-2\cos(\phi_1-\phi_2)\big]}{2\big(1-\sin^2\theta_1\cos(\phi_1-\phi_2)-\cos^2\theta_1\big)}\right]^{1/2}\nonumber \\
		&\quad=\lim_{\phi_2\rightarrow\phi_1}\left[\frac{\sin^2\theta_1\big[(c-\lambda)+k\cos\theta_1\big]^2\big[1-\cos(\phi_1-\phi_2)\big]}{\sin^2\theta_1\big[1-\cos(\phi_1-\phi_2)\big]}\right]^{1/2} \nonumber \\
		&\quad = \left[(c-\lambda+k\cos\theta_1)^2\right]^{1/2} \text{ for } \sin\theta_1 \neq 0.\nonumber
	\end{align}
	If $\sin\theta_1=0$, then considering the cases $\theta_1=0$ and $\theta_1=\pi$, one can obtain the values of the repeated limit in \eqref{eq5.8} as $|c-\lambda+k|$ and $|c-\lambda-k|$, respectively.
	
	Similarly, evaluating the other repeated limit yields
	\begin{align*}
		&\lim_{\theta_2\rightarrow\theta_1}\lim_{\phi_2\rightarrow\phi_1}\frac{\left[\begin{aligned}
				\left[\begin{aligned}
					a(\cos\theta_2-\cos\theta_1) + (c-\lambda)(\sin\theta_1\cos\phi_1-\sin\theta_2\cos\phi_2) \\
					+ k(\sin\theta_1\cos\phi_1\cos\theta_2-\sin\theta_2\cos\phi_2\cos\theta_1)
				\end{aligned}\right]^2 \\
				+ \left[\begin{aligned}
					b(\cos\theta_2-\cos\theta_1) + (c-\lambda)(\sin\theta_1\sin\phi_1-\sin\theta_2\sin\phi_2) \\
					+ k(\sin\theta_1\sin\phi_1\cos\theta_2-\sin\theta_2\sin\phi_2\cos\theta_1)
				\end{aligned}\right]^2
			\end{aligned}\right]^{1/2}}{\left[2\big(1-\sin\theta_1\sin\theta_2\cos(\phi_1-\phi_2)-\cos\theta_1\cos\theta_2\big)\right]^{1/2}} \\
		&\quad = \left[\big(a\sin\theta_1+(c-\lambda)\cos\phi_1\cos\theta_1+k\cos\phi_1\big)^2 +\big(b\sin\theta_1+(c-\lambda)\sin\phi_1\cos\theta_1+k\sin\phi_1\big)^2\right]^{1/2}.
	\end{align*}
	Equating these two repeated limits, we obtain the necessary condition
	\begin{equation}\label{eq5.9}
		\left[(c-\lambda+k\cos\theta_1)^2\right]^{1/2} = \left[\begin{aligned}
			&\big(a\sin\theta_1+(c-\lambda)\cos\phi_1\cos\theta_1+k\cos\phi_1\big)^2 \\
			&+ \big(b\sin\theta_1+(c-\lambda)\sin\phi_1\cos\theta_1+k\sin\phi_1\big)^2
		\end{aligned}\right]^{1/2}.
	\end{equation}
	For the fixed parameters $a, b, c, \lambda$ and $k$, the identity \eqref{eq5.9} must hold for all $0 \leq \theta_1 \leq \pi$ and $0 \leq \phi_1 < 2\pi$, except at the pair $(\tilde{\theta_1}, \tilde{\phi_1})$ corresponding to $x=N$ if $S$ passes through the north pole. Simplifying \eqref{eq5.9} yields
	\begin{equation}\label{eq5.10}
		\big[(c-\lambda)^2-k^2-(a^2+b^2)\big]\sin^2\theta_1 = 2\sin\theta_1\big[(c-\lambda)\cos\theta_1+k\big](a\cos\phi_1+b\sin\phi_1).
	\end{equation}
	For $\theta_1=\pi/2$, equation \eqref{eq5.10} reduces to
	\[
		(c-\lambda)^2-k^2-(a^2+b^2) = 2k(a\cos\phi_1+b\sin\phi_1), \quad k>0,
	\]
	which must hold for all $ \phi_1 \in [0, 2\pi)$, or for all $\phi_1 \in [0, 2\pi) \setminus \{\tilde{\phi_1}\}$ if $N = (\pi/2, \tilde{\phi_1})$. This yields $a=0$, $b=0$ and $c-\lambda=\pm k$.
	
	
	Conversely, under the conditions $a=0$, $b=0$ and $c-\lambda=\pm k$, the simultaneous limit in \eqref{eq5.7} takes the value $k(1 \pm \cos\theta_1)$. Therefore, the density in \eqref{eq5.6} is evaluated as
	\[
	\rho(x)= \frac{2}{2k^2(1\pm \cos\theta_1)}\times k(1 \pm \cos\theta_1)=\frac{1}{k}.
	\]
	By \eqref{eq2.3b}, the density at the north pole $N$ is given by $\rho(N)=\lim_{y \to N} 2|y_3-\lambda|/|y-N|^2$. Under the constraints $a=0$, $b=0$ and $c-\lambda=\pm k$, we have
	\begin{align*}
		\frac{2|y_3-\lambda|}{|y-N|^2}&=\frac{2|c+k\cos\theta_2-\lambda|}{(a+k\sin\theta_2 \cos\phi_2)^2+(b+k \sin\theta_2 \sin\phi_2)^2+(c+k \cos\theta_2-\lambda)^2}\\
		&=\frac{2k(1\pm \cos\theta_2)}{2k^2(1\pm \cos\theta_2)}\\
		&=\frac{1}{k},
	\end{align*}
	which yields the density $\rho(N)=1/k$. This completes the proof.	  
\end{proof}

\section{Convergent sequence of projections and limiting density}\label{section6}
Here, convergence of projections means that the sequence of image curves (or surfaces) given by the projections approaches a limit curve (or surface). We present several constructions in $\mathbb{R}^2$ and $\mathbb{R}^3$ that provide both affirmative and negative answers to the following question.
 
\begin{question}\label{question6.1}
	If a sequence of projections $\{\uppi^{(n)}\}$ converges to $\uppi$, does the corresponding density sequence $\{\rho_n\}$ converge to the density $\rho$ of $\uppi$?
\end{question}

\subsection{Constructions in $\mathbb{R}^2$}
\begin{figure}[h]
	\centering
	\subfloat[$\mathcal{C}^{(2)}$: $a_1^{(2)}a_2^{(2)}a_3^{(2)}a_4^{(2)}a_5^{(2)}a_6^{(2)}.$\label{fig7a}]{%
		\includegraphics[width=0.45\textwidth]{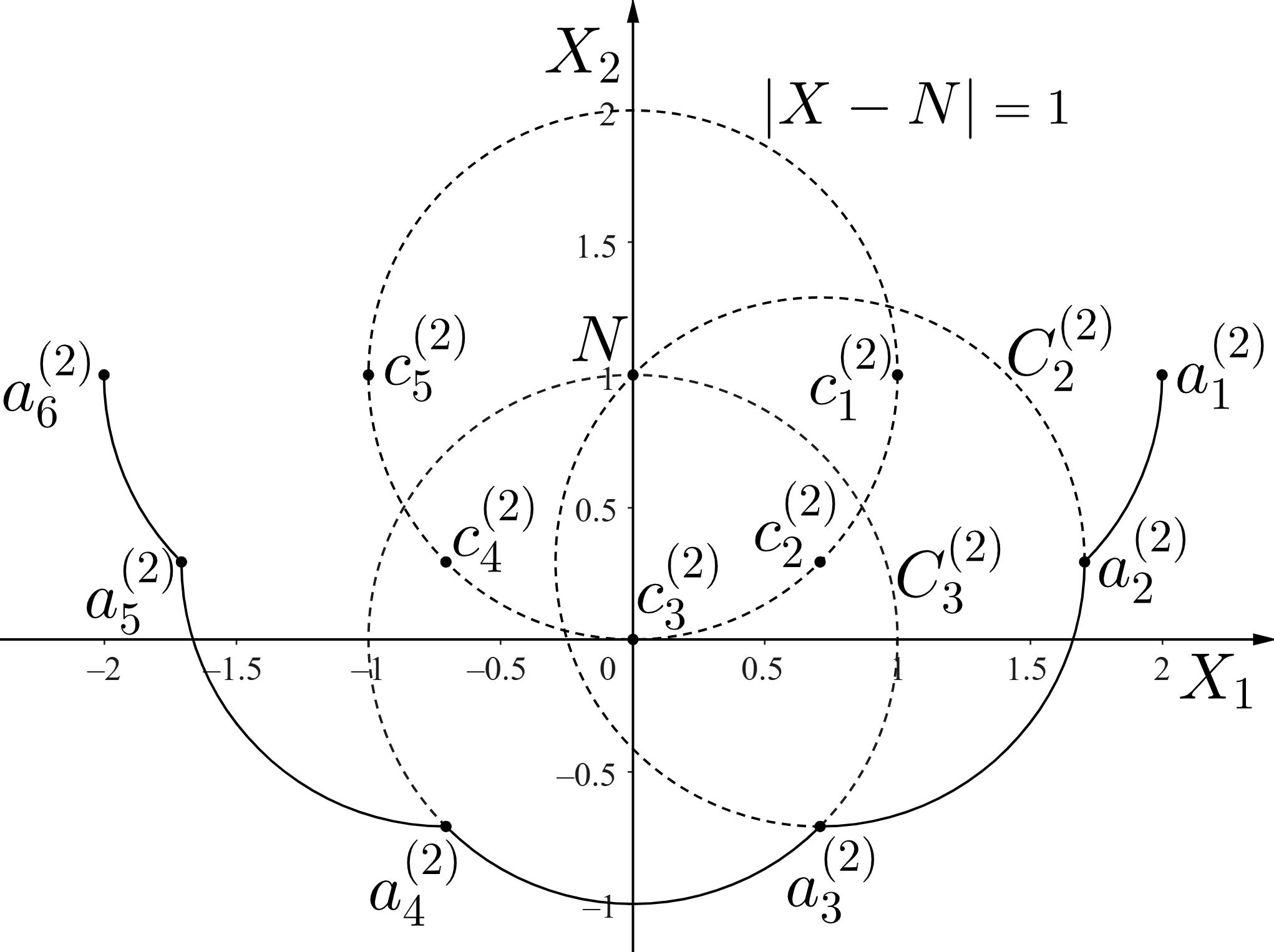}}%
	\hfill
	\subfloat[$\mathcal{C}^{(n)} \to \mathcal{C}$ as $n \to \infty$.\label{fig7b}]{%
		\includegraphics[width=0.45\textwidth]{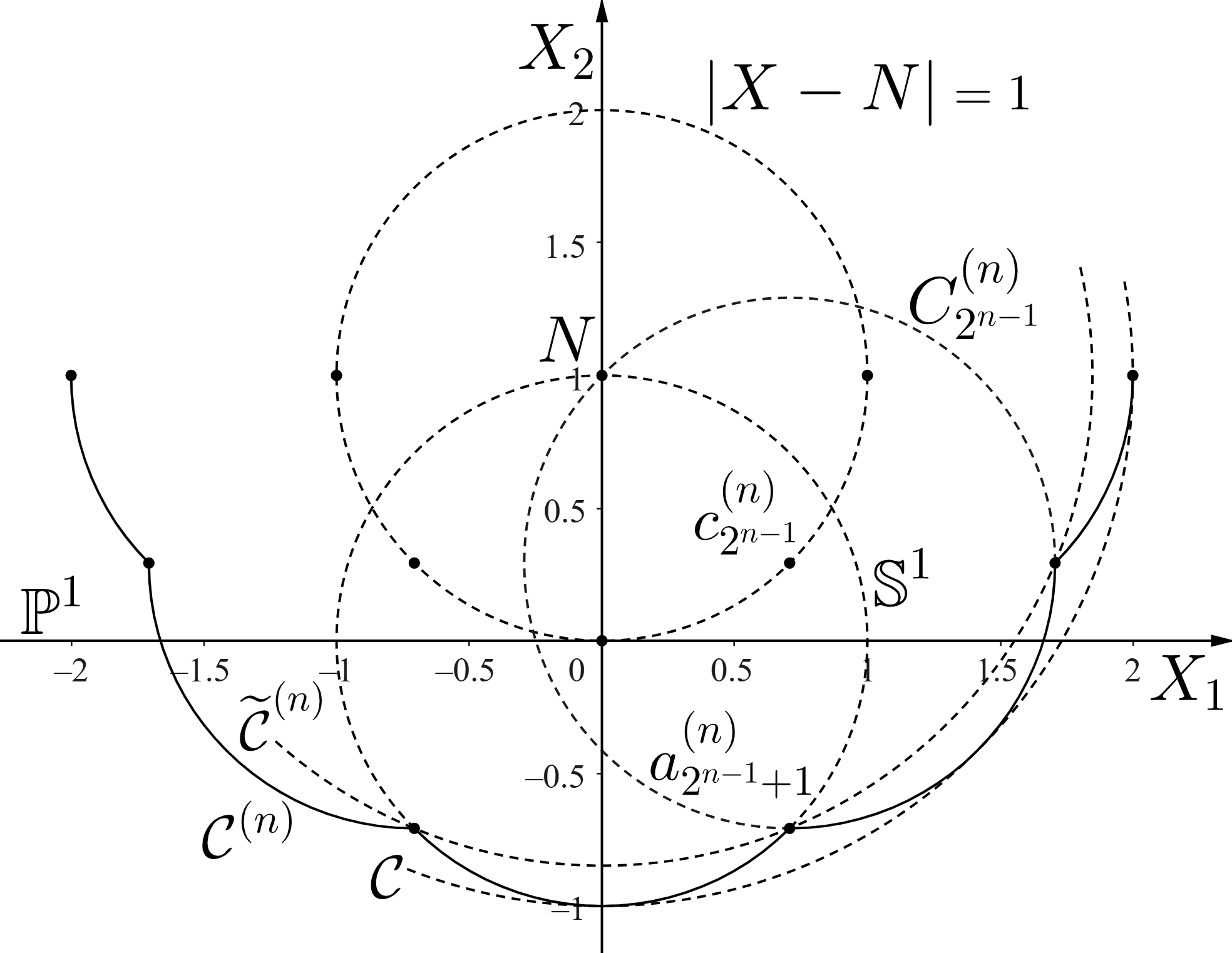}}
	
	\caption{Construction of $\mathcal{C}^{(n)}$ and its convergence. Projections of $\mathbb{P}^1$ on $\mathcal{C}^{(n)}$ and $\mathcal{C}$ both have the density $2/(1+x_1^2)$.} 
	\label{fig7}
\end{figure}

The following two constructions give positive answer to the \cref{question6.1}, i.e., $\{\uppi^{(n)}\}$ converges to $\uppi$ and $\{\rho_n\}$ converges to $\rho$.
\begin{construction}\label{construction6.1}
	We construct a convergent sequence of projections of the line $\mathbb{P}^1$ whose corresponding density sequence converges to the density of the limiting projection. First we construct a sequence of curves in $\mathbb{R}^2$, where the $n$-th curve is defined as follows:
	\begin{itemize}
		\item[(i)] Consider the semicircle $X_2=1-\sqrt{1-X_1^2}$, divide it into $2^n$ equal arcs, and label the endpoints of the arcs as $c_i^{(n)}$ for $i=1, \dots, 2^n+1$; see \cref{fig7a}.
		\item[(ii)] Draw the unit circles $C_i^{(n)}$ centered at $c_i^{(n)}$. For $i=1, \dots, 2^n$, label the point of intersection (other than $N=(0,1)$) of the circles $C_i^{(n)}$ and $C_{i+1}^{(n)}$ as $a_{i+1}^{(n)}$. Not only at the $n$-th stage, but also at any $k$-th stage, we choose $a_1^{(k)}=(2,1)$ and $a_{2^k+2}^{(k)}=(-2,1)$ lying on the circles $C_1^{(k)}$ and $C_{2^k+1}^{(k)}$, respectively.
		\item[(iii)]  For $i=1, \dots, 2^n+1$, consider the arc $\wideparen{a_i^{(n)}a_{i+1}^{(n)}}$ of the circle $C_i^{(n)}$ that does not contain $N$. The $n$-th curve is then constructed as the concatenation of these $2^n+1$ arcs, expressed as 
		\[
		\mathcal{C}^{(n)} : \wideparen{a_1^{(n)}a_2^{(n)}} \cup \dots \cup \wideparen{a_{2^{n}}^{(n)}a_{2^{n}+1}^{(n)}} \cup \wideparen{a_{2^{n}+1}^{(n)}a_{2^{n}+2}^{(n)}}.
		\]
	\end{itemize}
	The sequence $\{\mathcal{C}^{(n)}\}$ converges to the semicircle
	\[
	\mathcal{C} : X_2=1-\sqrt{4-X_1^2}.
	\]
	Although this convergence is intuitively clear (see \cref{fig7b}), we provide a proof below. With respect to the north pole $N=(0,1)$, each stereographic projection $\uppi^{(n)} : \mathbb{P}^1 \to \mathcal{C}^{(n)}$ possesses the density $\rho_n(x_1)=2/(1+x_1^2)$ for $x_1 \in \mathbb{R}$ (see \cref{subsubsection3.1.1}), though $\uppi^{(n)}$ is not differentiable at ${\left(\uppi^{(n)}\right)}^{-1}\left(a^{(n)}_i\right)$ for $i=2,\dots,2^n+1$.
	The fact that $\uppi^{(n)}$ is differentiable almost everywhere in $\mathbb{P}^1$ is consistent with Stepanov's theorem. The limiting projection $\uppi : \mathbb{P}^1 \to \mathcal{C}$ is differentiable everywhere with the same density $\rho(x_1)=2/(1+x_1^2)$.
\end{construction}

\begin{proof}[Proof of $\mathcal{C}^{(n)} \to \mathcal{C}$ in \cref{construction6.1}]
The convergence $\mathcal{C}^{(n)} \to \mathcal{C}$ follows from the fact that the curve $\mathcal{C}^{(n)}$ is sandwiched between the circle $X_1^2+(X_2-1)^2=4$ and the circle $\widetilde{\mathcal{C}}^{(n)}$ containing all $a^{(n)}_i$, given by
\begin{equation}\label{eq6.1}
	\widetilde{\mathcal{C}}^{(n)} : |X-(0,1)|^2=\left|a^{(n)}_{2^{n-1}+1}-(0,1)\right|^2,
\end{equation}
and the sequence of circles $\{\widetilde{\mathcal{C}}^{(n)}\}$ converges to $X_1^2+(X_2-1)^2=4$. The coordinates of $a^{(n)}_{2^{n-1}+1}$ are determined by the intersection of the unit circle $\mathbb{S}^1$ with the circle $\big|X-c_{2^{n-1}}^{(n)}\big|=1$. Let $X_1=\cos\theta, X_2=1-\sin\theta, 0\leq \theta \leq \pi$ be the parametrization of the semicircle $X_2=1-\sqrt{1-X_1^2}$, where $\theta=\theta_0^{(n)}$ corresponds to the point $c_{2^{n-1}}^{(n)}$. By construction, we have $\theta_0^{(n)}=\left(\pi/2-\pi/2^n\right)$, which yields
\[
c_{2^{n-1}}^{(n)} = \left(\cos\left(\frac{\pi}{2} - \frac{\pi}{2^{n}}\right), \, 1 - \sin\left(\frac{\pi}{2} - \frac{\pi}{2^{n}}\right)\right) = \left(\sin\left(\frac{\pi}{2^{n}}\right), \, 1 - \cos\left(\frac{\pi}{2^{n}}\right)\right).
\]
Now, solving the equations for $\mathbb{S}^1 : X_1^2+X_2^2=1$ and $\big|X-c_{2^{n-1}}^{(n)}\big|=1$, namely
\[
\left(X_1-\sin\left(\frac{\pi}{2^{n}}\right)\right)^2+\left(X_2-1+\cos\left(\frac{\pi}{2^{n}}\right)\right)^2=1,
\]
we obtain the intersection point
\[
a^{(n)}_{2^{n-1}+1}=\left(\sin\left(\frac{\pi}{2^{n}}\right),-\cos\left(\frac{\pi}{2^{n}}\right)\right).
\]
Substituting the coordinates of $a^{(n)}_{2^{n-1}+1}$ into \eqref{eq6.1}, the explicit equation of $\widetilde{\mathcal{C}}^{(n)}$ is obtained as
\[
\widetilde{\mathcal{C}}^{(n)} : X_1^2 + (X_2-1)^2 = \sin^2\left(\frac{\pi}{2^{n}}\right) + \left(\cos\left(\frac{\pi}{2^{n}}\right) + 1\right)^2.
\]
Clearly, the sequence $\{\widetilde{\mathcal{C}}^{(n)}\}$ converges to $X_1^2+(X_2-1)^2=4$, thereby completing the proof.
\end{proof}

\begin{construction}\label{construction6.2}
	This construction discusses a convergent sequence of projections on the unit circle $\mathbb{S}^1$ whose corresponding density sequence converges to the density of the limiting projection. We construct a sequence of curves in $\mathbb{R}^2$, where the $n$-th curve is defined as follows:
	\begin{itemize}
		\item[(i)] Consider the line segment $\overline{AB}$ joining $A=(0,0)$ and $B=(1,0)$ and divide it into $n$ equal parts. Label the endpoints of the parts as $a_i^{(n)}=(i/n,0)$ for $i=0,\dots,n$. 
		\item[(ii)] For each $i=0,\dots,n-1$, draw the circle passing through the points $N=(0,1)$, $a_i^{(n)}$ and $a_{i+1}^{(n)}$ and consider the arc $\wideparen{a_i^{(n)} a_{i+1}^{(n)}}$ of this circle which does not contain $N$.
		\item[(iii)] The $n$-th curve is constructed as the concatenation of these arcs, given by
		\[
		\mathcal{C}^{(n)}: \wideparen{a_0^{(n)} a_{1}^{(n)}} \cup \wideparen{a_1^{(n)} a_{2}^{(n)}} \cup \dots \cup \wideparen{a_{n-1}^{(n)} a_{n}^{(n)}}.
		\]
	\end{itemize}
	Clearly, the curve sequence $\{\mathcal{C}^{(n)}\}$ converges to the line segment $\overline{AB}$. Now we consider the stereographic projection $\uppi^{(n)}$ of $\mathcal{C}^{(n)}$ on the unit circle $\mathbb{S}^1$ with respect to the north pole $N=(0,1)$. For $i=0, \dots, n-1$, the arc $\wideparen{a_i^{(n)} a_{i+1}^{(n)}}$ has radius $\sqrt{(i^2+n^2)((i+1)^2+n^2)}/2n^2$, hence by \cref{circ proj}, density for the projection of this arc is given by $2n^2/\sqrt{(i^2+n^2)((i+1)^2+n^2)}$. Thus, the density for each $\mathcal{C}^{(n)}$ is piecewise defined on $n$ arcs except at the points $a_i^{(n)}$. Because two consecutive arcs $\wideparen{a_{j-1}^{(n)} a_{j}^{(n)}}$ and $\wideparen{a_j^{(n)} a_{j+1}^{(n)}}$ have different radii, the densities of these arcs do not match at the point $a_j^{(n)}$. As $n$ goes to infinity, $a_i^{(n)}$ converges to $a_{i+1}^{(n)}$ at a point, say $(x_1,0)$. Then, as $i/n \to x_1$, the limiting density at $(x_1,0)$ is given by
	\[
	\lim_{n \to \infty} \frac{2n^2}{\sqrt{(i^2+n^2)((i+1)^2+n^2)}}= \frac{2}{1+x_1^2}.
	\]
	This limiting density matches the density of the stereographic projection of the limiting curve $\overline{AB}$ on $\mathbb{S}^1$ with respect to the north pole $N=(0,1)$.
\end{construction}
The idea of \cref{construction6.2} is generalized in the following result, which gives a geometric interpretation of the density of the chordal distance.
\begin{theorem}\label{theorem6.1}
	Let $\uppi$ be the stereographic projection of a subset $D \subset \mathbb{R}^2$ on the unit circle $\mathbb{S} : X_1^2+(X_2-(\lambda-1))^2=1$ with respect to the north pole $N=(0,\lambda)$. For $x \neq N$, the density of the chordal distance at $x \in D$, given by $\rho(x)=\lim_{y \to x}|\uppi(y)-\uppi(x)|/|y-x|$, $x,y \in D$, equals the reciprocal of the limiting radius of the circle passing through the points $N$, $x$ and $y$, as $y \to x$.
\end{theorem}

\begin{proof}
	Let $x=(x_1,x_2)$ and $y=(y_1,y_2)$ be two distinct points in $D$. Then, the circumradius of the triangle formed by the vertices $N=(0,\lambda)$, $x$ and $y$ is given by $R=|x-N||y-N||x-y|/(4 \Delta)$, where $\Delta$ is the area of the triangle. Using the area formula $\Delta=|x_1(y_2-\lambda)-y_1(x_2-\lambda)|/2$, we obtain
	\[
	\frac{1}{R}=\frac{2|x_1(y_2-\lambda)-y_1(x_2-\lambda)|}{|x-N||y-N||x-y|}=\frac{g(x,y)}{|x-y|}=\frac{|\uppi(x)-\uppi(y)|}{|x-y|},
	\]
	where $g(x,y)$ is the chordal distance between $x$ and $y$, as obtained in \eqref{eq2.3a}. This completes the proof.
\end{proof}

\subsection{Constructions in $\mathbb{R}^3$}
It is straightforward to construct a sequence of projections of the plane $\mathbb{P}^2: X_3=0$ whose densities do not exist, whereas the density of the limiting projection exists. For instance, one may take a sequence of differentiable projections (not of the form \eqref{eq4.14} or \eqref{eq4.15}) that converges to a projection of the form \eqref{eq4.14} or \eqref{eq4.15}. We now demonstrate the converse: specifically, in the following construction, we present a sequence of non-differentiable projections whose densities exist everywhere, yet the density of the limiting projection fails to exist.

\begin{figure}[H]
	\centering
	\includegraphics[width=0.65\linewidth]{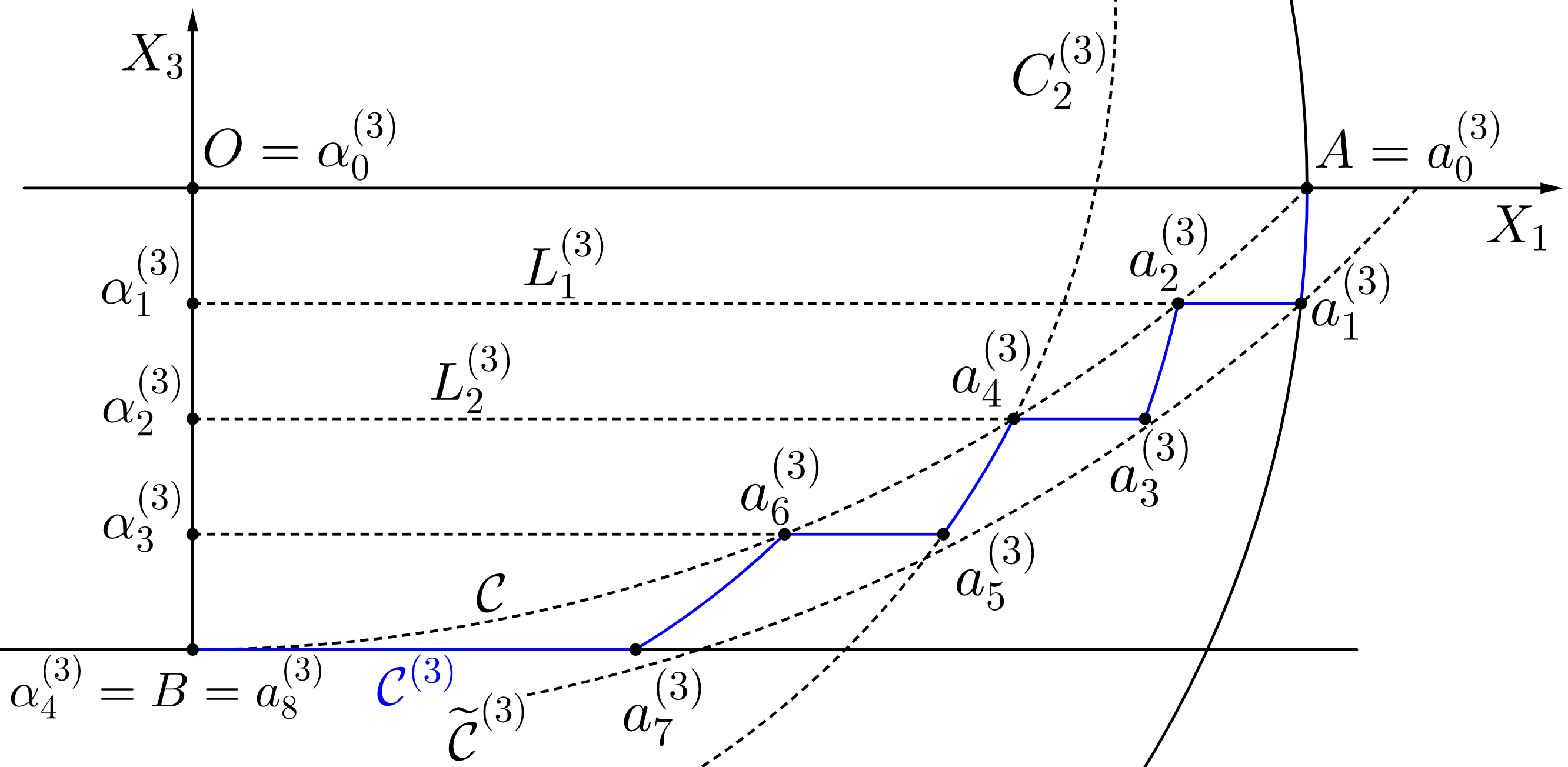}
	\caption{$\mathcal{C}^{(3)}: a_0^{(3)}a_1^{(3)}a_2^{(3)}a_3^{(3)}a_4^{(3)}a_5^{(3)}a_6^{(3)}a_7^{(3)}a_8^{(3)}$.}
	\label{fig8}
\end{figure}

\begin{construction}\label{construction4.2}
	First, we construct a sequence of curves $\{\mathcal{C}^{(n)}\}$ in the fourth quadrant of the $X_1X_3$-plane such that the limiting curve is the circular arc  
\begin{equation}\label{eq6.2}
	\mathcal{C} : X_1^2+(X_3-1)^2=2, \, X_1 \geq 0, \, X_3 \leq 0.
\end{equation} The $n$-th curve $\mathcal{C}^{(n)}$ for $n \geq 1$ is constructed through the following steps:
\begin{itemize}
	\item[(i)] Consider the points $O=(0,0)$, $A=(1,0)$ and $B=(0,1-\sqrt{2})$. Divide the segment $\overline{OB}$ into $2^{n-1}$ equal parts and denote the endpoints of the parts as $O=\alpha_0^{(n)}, \alpha_1^{(n)}, \dots, \alpha_{2^{n-1}}^{(n)}=B$; see \cref{fig8}.
	\item[(ii)] Denote the lines parallel to the line $X_3=0$ and passing through $\alpha_i^{(n)}$ as $L_i^{(n)}$ for $i=0, \dots,2^{n-1}$. Note that $L_0^{(n)} : X_3=0$ and $L_{2^{n-1}}^{(n)} : X_3=1-\sqrt{2}$.
	\item[(iii)] For $i=0, \dots, 2^{n-1}$, denote the point of intersection of $L_i^{(n)}$ and the arc $\mathcal{C}$ as $a_{2i}^{(n)}$. Note that $A=a_0^{(n)}$ and $B=a_{2^n}^{(n)}$.
	\item[(iv)] For $i=0,\dots,2^{n-1}-1$, draw $2^{n-1}$ circles $C_i^{(n)}$, each having the tangent line $X_3=1$ at $N_1=(0,1)$ and passing through $a_{2i}^{(n)}$.
	
	\item[(v)] For $i=1, \dots, 2^{n-1}$, denote the point of intersection of $L_i^{(n)}$ and $C_{i-1}^{(n)}$ as $a_{2i-1}^{(n)}$.
\end{itemize}    
The $n$-th curve is constructed as the concatenation of the circular arcs and the line segments given by
\[
\mathcal{C}^{(n)}:\wideparen{a_0^{(n)}a_1^{(n)}} \cup \overline{a_1^{(n)}a_2^{(n)}} \cup \wideparen{a_2^{(n)}a_3^{(n)}} \cup \overline{a_3^{(n)}a_4^{(n)}} \cup \dots \cup \wideparen{a_{2^n-2}^{(n)}a_{2^n-1}^{(n)}} \cup \overline{a_{2^n-1}^{(n)}a_{2^n}^{(n)}}.
\]
\noindent The sequence $\{\mathcal{C}^{(n)}\}$ converges to $\mathcal{C}$; a proof is given below. Now take the surfaces of revolution of $\mathcal{C}^{(n)}$ and $\mathcal{C}$ about the $X_3$-axis, and denote them by $\mathcal{S}^{(n)}$ and $\mathcal{S}$, respectively. By \cref{construction4.1}, it can be concluded that for the north pole $N=(0,0,1)$, the density exists everywhere for the projection of $\mathbb{P}^2$ on $\mathcal{S}^{(n)}$. However, by \cref{theorem4.4}, the density does not exist for the projection of $\mathbb{P}^2$ on $\mathcal{S}$.
\end{construction}
\begin{proof}[Proof of $\mathcal{C}^{(n)} \to \mathcal{C}$ in \cref{construction4.2}]
The convergence $\mathcal{C}^{(n)} \to \mathcal{C}$ follows from the fact that $\mathcal{C}^{(n)}$ is sandwiched between the arcs $\mathcal{C}$ and 
\[
\widetilde{\mathcal{C}}^{(n)} : X_1^2+(X_3-1)^2=\bigl|N_1 a_1^{(n)}\bigr|^2, \, X_1 \geq 0, \, X_3 \leq 0,
\]
and that $\widetilde{\mathcal{C}}^{(n)} \to \mathcal{C}$ as $n \to \infty$. Note that $N_1=(0,1)$. To show that $\mathcal{C}^{(n)}$ lies between $\mathcal{C}$ and $\widetilde{\mathcal{C}}^{(n)}$, it is sufficient to prove that $|N_1a_{2i+1}^{(n)}| \leq |N_1a_1^{(n)}|$ for $i=0,\dots, 2^{n-1}-1$. Then, showing that $|N_1a_1^{(n)}|^2 \to 2$ as $n \to \infty$ establishes the desired convergence.

\noindent For $i=0, \dots,2^{n-1}-1$, let the equation of $C_i^{(n)}$ be
\begin{equation}\label{eq6.3}
	C_i^{(n)}: X_1^2+(X_3-\beta_i)^2=(1-\beta_i)^2,
\end{equation}
and by construction we have $\alpha_i^{(n)}=(0,i(1-\sqrt{2})/2^{n-1})$. Solving the equations of $\mathcal{C}$ and $C_i^{(n)}$ given by \eqref{eq6.2} and \eqref{eq6.3}, respectively, and using the coordinates of $\alpha_i^{(n)}$, we obtain
\begin{equation}\label{eq6.4}
	\beta_i=\frac{i(1-\sqrt{2})/2^{n-1}}{\big[i(1-\sqrt{2})/2^{n-1}\big]-1}.
\end{equation}
Let $(x_1,x_3)$ be any point on $C_i^{(n)}$; then using \eqref{eq6.3} we get
\begin{equation}\label{eq6.5}
	\left|(x_1,x_3)-(0,1)\right|^2=x_1^2+(x_3-1)^2=2(1-\beta_i)(1-x_3).
\end{equation}
In \eqref{eq6.5}, setting $x_3=(i+1)(1-\sqrt{2})/2^{n-1}$ and substituting the value of $\beta_i$ from \eqref{eq6.4} yields 
$$\bigl|N_1a_{2i+1}^{(n)}\bigr|^2=2\left(1+\frac{1}{i+2^{n-1}/(\sqrt{2}-1)}\right),$$
which clearly shows that $\bigl|N_1a_{2i+1}^{(n)}\bigr| \leq \bigl|N_1a_1^{(n)}\bigr|$ for $i=0,\dots, 2^{n-1}-1$. Because $\bigl|N_1a_1^{(n)}\bigr|^2 \to 2$ as $n \to \infty$, the desired convergence is established.
\end{proof}

\section{Concluding remarks}

For the projection of $\mathbb{P}^1$ with respect to the north pole $N=(0,1)$, we evaluated in \eqref{eq3.2-1} that 
\[\mathfrak{D}^* = \left\{ \rho : \rho(x) = \sqrt{\big(t(x_1) + x_1 t'(x_1)\big)^2 + t'(x_1)^2} ~ \text{ for some differentiable function } t(x_1) \right\}.
\] In the case of the projection of $\mathbb{P}^2$ with respect to $N=(0,0,\lambda)$, \cref{theorem4.4} gives
\[
\mathfrak{D}^* = \left\{\frac{|\lambda-k|}{|\lambda|}, \frac{2|\lambda||\lambda-k|}{|x|^2+\lambda^2}\right\}, ~ k \neq\lambda.
\]
However, the class of densities $\mathfrak{D}$ defined in \eqref{D} is not studied in this article. The geometric interpretation of the density in $\mathbb{R}^2$ given in \cref{theorem6.1} allows one to visualize the non-existence of density for an open set (see \cref{thm2.3}), the density for the projection of a circle (see \cref{circ proj}), and so on. It would also be interesting to explore similar interpretations of the density in higher dimensions.

\section*{Acknowledgement}

I am grateful to my supervisor, Prof. Swadesh Kumar Sahoo, for suggesting stereographic projection as a topic to explore further and for his constant support, guidance, and helpful discussions.

%

\section*{Funding}

This work was supported by the DST-INSPIRE Fellowship (Code: IF210630).

\section*{Conflicts of interest}
The author declares no conflict of interest.


\appendix

\section{Approximation of $\uppi(x)$ for $\rho(x)=2$}\label{appA}
 Here we assume $x \in \mathbb{R}$, where for simplicity we write $x$ and $t(x)$ in place of $x_1$ and $t(x_1)$, respectively, as used in \cref{subsection3.1.2}.
 
\paragraph{Asymptotic behavior and the choice of approximation} Let us analyze the asymptotic behavior of $x(\theta)$ in \eqref{eq3.10}, given by 
\[
x= \frac{1}{\sqrt{|\sin\theta|}}\left(K-\frac{1}{2}\int\sqrt{|\sin \theta|}\,d\theta\right).
\]
As $\theta \to 0$ (i.e., $\sin \theta \sim \theta$), we obtain
\[
x \sim \frac{1}{\sqrt{|\theta|}}\left(K-\frac{\theta\sqrt{|\theta|}}{3}\right) \sim \frac{K}{\sqrt{|\theta|}},
\]
which yields the asymptotic expression for $t = 2\cos\theta - 2x\sin \theta$ (from \eqref{parametrization}) as
\[
t = 2\cos\theta - 2x\sin \theta \sim 2 - 2x\theta \sim 2 - \frac{2K^2\sgn(\theta)}{x},
\]
where $\sgn$ is the signum function.
Similarly, as $\theta \to \pi$, we obtain 
\[
x \sim \frac{1}{\sqrt{|\pi-\theta|}}\left(K+\frac{(\pi-\theta)\sqrt{|\pi-\theta|}}{3}\right) \sim \frac{K}{\sqrt{|\pi-\theta|}},
\]
which leads to
\[
t = 2\cos\theta - 2x\sin \theta \sim -2 - 2x(\pi-\theta) \sim -2 - \frac{2K^2\sgn(\pi-\theta)}{x}.
\]
These results demonstrate that as $x \to \pm\infty$, the solution $t(x)$ to the ODE \eqref{eq3.7} approaches a constant limit at an algebraic rate of $O(x^{-1})$. Consequently, approximating such solutions over the interval $(-\infty, \infty)$ using rational Chebyshev functions will give rapid, exponential convergence.

\paragraph{Rational Chebyshev functions} The rational Chebyshev functions $TB_n$ on the interval $(-\infty,\infty)$ are defined by
\begin{equation}\label{A0}
	TB_n(x) = T_n\left(\frac{x}{\sqrt{L^2+x^2}}\right),
\end{equation}
where $T_n$ denotes the standard Chebyshev polynomial of degree $n$ on $[-1,1]$ and $L$ is a constant map parameter (see \cite[Appendix A.7 (p.~507)]{Boyd}). Assuming $L=1$, the first few functions are given by
\[
TB_0(x) = 1, \quad TB_1(x) = \frac{x}{\sqrt{x^2+1}}, \quad TB_2(x) = \frac{x^2-1}{x^2+1}, \quad TB_3(x) = \frac{x(x^2-3)}{(x^2+1)^{3/2}},
\]
and so on.

\paragraph{Approximation}
Let the approximate solution to the non-linear ODE
\begin{equation}\label{A1}
	(x^2+1)(t')^2 + 2xtt' + t^2 - 4 = 0
\end{equation}
be represented by the expansion
\[
t_n(x) = \sum_{i=0}^{n} c_i TB_i(x),
\]
where $TB_i(x)$ denote the rational Chebyshev functions. We define the corresponding residual function as
\begin{equation}\label{residual}
	R(x) := (x^2+1)(t_n')^2 + 2xt_n t_n' + t_n^2 - 4.
\end{equation}
To determine the unknown coefficients $c_i$, we employ the collocation method. By requiring the residual to vanish at a prescribed set of collocation points $\{x_i\}$, we obtain a system of algebraic equations $R(x_i) = 0$, whose solutions yield the coefficients $c_i$.

In standard Chebyshev polynomial approximations on a bounded interval, the classical Gauss-Chebyshev grid points \cite[Appendix A.2 (p.~498)]{Boyd} are given by
\[ x_i = \cos\left[ \frac{(2i-1)\pi}{2n} \right], \quad i = 1, \ldots, n. \]
However, when dealing with rational Chebyshev functions on the interval $(-\infty,\infty)$, the relation \eqref{A0} (with map parameter $L=1$) transforms these collocation points into
\[ x_i = \cot\left[ \frac{(2i-1)\pi}{2n} \right], \quad i = 1, \ldots, n. \]

Consider the initial condition $t(0) = 0.5$ for the ODE \eqref{A1}, alongside a third-order ($n=3$) approximation 
\[ t_3(x) = c_0 + c_1 \frac{x}{\sqrt{x^2+1}} + c_2 \frac{x^2-1}{x^2+1} + c_3 \frac{x(x^2-3)}{(x^2+1)^{3/2}}. \]
Imposing the initial condition $t_3(0) = 0.5$ yields the constraint
\begin{equation}\label{A2}
	c_0 - c_2 = 0.5.
\end{equation}
The vanishing of the residual at the rational Gauss-Chebyshev nodes $x_1 = \cot(\pi/6)$, $x_2 = \cot(3\pi/6)$, and $x_3 = \cot(5\pi/6)$ generates three additional non-linear equations:
\begin{equation}\label{A3}
	(x_i^2+1)t'_3(x_i)^2 + 2x_i t_3(x_i) t'_3(x_i) + t_3(x_i)^2 - 4 = 0, \quad i = 1, 2, 3.
\end{equation}

Solving the equations in \eqref{A2} and \eqref{A3} using \textit{Mathematica} produces eight distinct solution sets for $c_i$. Among these, two particular sets,
\[ c_0 = 0.282309, \quad c_1 = 1.86382, \quad c_2 = -0.217691, \quad c_3 = -0.0242255, \]
and
\[ c_0 = 0.282309, \quad c_1 = -1.86382, \quad c_2 = -0.217691, \quad c_3 = 0.0242255, \]
give the approximations to the original solution curves $t^+$ and $t^-$ of \eqref{A1}, respectively. For higher-order approximations ($n > 3$), out of at most $2^n$ solution sets for $c_i$, the sets that best approximate $t^+$ and $t^-$ are those for which the sum of squared residuals \eqref{residual} (evaluated across a large set of points) is minimized. Another way to find the best coefficient sets is to solve \eqref{A2} and \eqref{A3} in \textit{Mathematica} using \texttt{FindRoot} with a suitable initial guess. \cref{table1} and \cref{table2} list several computed coefficient sets tracing the $t^+$ and $t^-$ branches, respectively.
\begin{table}[H]
	\tbl{Rational Chebyshev coefficients $(c_0, c_1, \dots, c_n)$ tracing the $t^+$ branch.}
	{\begin{tabular}{ll} \toprule
			$n$ & $(c_0, c_1, \dots, c_n)$  \\ \midrule
			$3$  & $(0.282309, 1.86382, -0.217691, -0.0242255)$ \\[1ex]
			\midrule
			$4$  & $(0.271507, 1.86577, -0.225893, 0.0148526, 0.00260031)$ \\[1ex]
			\midrule
			$5$  & $(0.274417, 1.86460, -0.230621, 0.0159290, -0.00503825, 0.0239355)$ \\[1ex]
			\midrule
			$9$  & $\bigl(0.272388, 1.86511, -0.228748, 0.0177688, -0.00588636, 0.0396222, -0.0105590,  0.0183596,$ \\ 
			& $ -0.00580772, 0.00612193 \bigr)$ \\[1ex]
			\midrule
			$10$ & $\bigl(0.271296, 1.86526, -0.227832, 0.0176327, -0.00587799, 0.0396249, -0.0105460, 0.0187132, $ \\ 
			& \, $ -0.00583275, 0.0110609, -0.00203636 \bigr)$ \\
			
			\bottomrule
	\end{tabular}}
	\label{table1}
\end{table}

\begin{table}[H]
	\tbl{Rational Chebyshev coefficients $(c_0, c_1, \dots, c_n)$ tracing the $t^-$ branch.}
	{\begin{tabular}{ll} \toprule
			$n$ & $(c_0, c_1, \dots, c_n)$  \\ \midrule
			$3$  & $(0.282309, -1.86382, -0.217691, 0.0242255)$ \\[1ex]
			\midrule
			$4$  & $(0.271507, -1.86577, -0.225893, -0.0148526, 0.00260031)$ \\[1ex]
			\midrule
			$5$  & $(0.274417, -1.86460, -0.230621, -0.0159290, -0.00503825, -0.0239355)$ \\[1ex]
			\midrule
			$9$  & $\bigl(0.272388, -1.86511, -0.228748, -0.0177688, -0.00588636, -0.0396222, -0.0105590,  -0.0183596,$ \\ 
			& $ -0.00580772, -0.00612193 \bigr)$ \\[1ex]
			\midrule
			$10$ & $\bigl(0.271296, -1.86526, -0.227832, -0.0176327, -0.00587799, -0.0396249, -0.0105460, -0.0187132, $ \\ 
			& \, $ -0.00583275, -0.0110609, -0.00203636 \bigr)$ \\
			
			\bottomrule
	\end{tabular}}
	\label{table2}
\end{table}

\end{document}